\documentclass[11pt]{aims}
\usepackage{amsmath, amssymb, mathrsfs, accents}
\usepackage{bbm}
  \usepackage{paralist}
  \usepackage{graphics} 
  \usepackage{epsfig} 
\usepackage{graphicx}  \usepackage{epstopdf}
 \usepackage[colorlinks=true]{hyperref}
 \hypersetup{urlcolor=blue, citecolor=red}
 \usepackage[toc,page]{appendix}
\usepackage{chngcntr}

\usepackage{listings}
\usepackage{color} 
\definecolor{mygreen}{RGB}{28,172,0} 
\definecolor{mylilas}{RGB}{170,55,241}

\usepackage{titlesec}
\titleformat{\section}{\Large\bfseries}{\thesection.}{4pt}{}
\titleformat{\subsection}{\large\bfseries}{\thesection.\arabic{subsection}.}{4pt}{}
\titleformat{\subsubsection}{\bfseries}{\thesection.\arabic{subsection}.\arabic{subsubsection}.}{4pt}{}
\titleformat*{\paragraph}{\bfseries}
\titleformat*{\subparagraph}{\bfseries}
\usepackage[margin=1.2in]{geometry}

  \def\currentyear{}
   \def\currentmonth{}
    \def\ppages{}
     \def\DOI{}

\newtheorem{theorem}{Theorem}[section]

\newtheorem{claim}[theorem]{Claim}

\newtheorem{lemma}[theorem]{Lemma}
\newtheorem{proposition}[theorem]{Proposition}
\theoremstyle{definition}
\newtheorem{definition}[theorem]{Definition}
\newtheorem{remark}[theorem]{Remark}

\newcommand{\Rb}{\mathbb{R}}
\newcommand{\Lc}{\mathcal{L}}
\newcommand{\Hc}{\mathcal{H}}
\newcommand{\Kc}{\mathcal{K}}
\newcommand{\Vc}{\mathcal{V}}
\newcommand{\Sc}{\mathcal{S}}
\newcommand{\Ec}{\mathcal{E}}
\newcommand{\Oc}{\mathcal{O}}
\newcommand{\Ac}{\mathcal{A}}

\newcommand{\Cc}{\mathcal{C}}
\newcommand{\Mc}{\mathcal{M}}

\newcommand{\Wc}{\mathcal{W}}

\newcommand{\pa}{\partial}

\newcommand{\ex}{\textup{ex}}

\newcommand{\Ls}{\mathscr{L}}

\newcommand{\Hs}{\mathscr{H}}
\newcommand{\As}{\mathscr{A}}

\newcommand{\vep}{\varepsilon}

\newcommand{\cK}{\chi_{_K}}
\newcommand{\out}{\textup{ex}}

\numberwithin{equation}{section}

 \title[Blowup for the 3D Keller-Segel system]{Nonradial blowup for the 3D Keller-Segel system}

\author[T. T. Cao, V. T. Nguyen, N. Nouaili, H. Zaag]{}

\medskip

 \keywords{Smoluchowski equation, Keller-Segel system, Self-gravitating collapse, Blowup solution, singularity formation\\
 $^\ast$Department of Mathematics, National Taiwan University, Taiwan (corresponding author)\\
$^\ddagger$Vietnam National University, Ho Chi Minh City, Vietnam\\
$^\S$CEREMADE, Université Paris Dauphine-PSL, France\\
$^\natural$LAGA, Institut Galilée, Université Sorbonne Paris Nord, France\\
$^\dagger$Department of Mathematics and Physics, University of Information Technology, Ho Chi Minh City, Vietnam\\
}

\email[T. T. Cao]{tinhct@uit.edu.vn}
 \email[V. T. Nguyen]{vtnguyen@ntu.edu.tw}
 \email[N. Nouaili]{nouaili@ceremade.dauphine.fr}
 \email[H. Zaag]{Hatem.Zaag@math.cnrs.fr}

\begin{document}
\maketitle
\centerline{Thanh Tinh Cao$^{\dagger, \ddagger}$, Van Tien Nguyen$^\ast$, Nejla Nouaili$^\S$, Hatem Zaag$^\natural$}
\medskip


\begin{abstract} We construct finite-time blowup solutions to the three-dimensional Keller–Segel system (also known as the Smoluchowski equation) exhibiting a genuinely nonradial singularity. In contrast to the predominantly radially symmetric blowup mechanisms previously studied, our solutions concentrate at a single point with an explicit anisotropic profile. More precisely, the blowup occurs only at the origin, and the final profile satisfies
$$
u(x,T)\sim
\left(\frac{|\log |X||}{9b|X|}\right)^{1/3},
\qquad
X=\sum_{i=1}^{3}x_i^6,
\qquad b=\frac{1}{9\cdot30400}.
$$
The construction is based on a refined matched asymptotic analysis around a sixth-order neutral mode of the linearized self-similar operator. The main difficulty lies in controlling the nonlocal interaction without the radial partial-mass formulation. To overcome this, we combine a divergence-form correction of the approximate profile, spectral decomposition, weighted energy estimates, and outer estimates based on the Hermite semigroup. These estimates reduce the nonlinear dynamics to a finite-dimensional problem, which is resolved by a topological argument. Our result provides a new mechanism of anisotropic singularity formation in a three-dimensional nonlocal aggregation–diffusion equation.
\end{abstract}

\bigskip

\section{Introduction.}
In this paper, we consider the three-dimensional Keller-Segel system
\begin{equation}\label{eq:Smo}
\pa_t u= \Delta u - \nabla \cdot (u \Psi_u) ,  \quad  (x,t) \in \Rb^3 \times \Rb_+,
\end{equation}
where $u(t): x \in \Rb^3 \to \Rb$, and prescribe the initial datum $u(0) = u_0$, the vector $\Psi_u$ is the gradient of the Newtonian potential generated by $u$ defined by
\begin{equation}
\Psi_u = -\frac{1}{4\pi} \frac{x}{|x|^3} \ast u. \label{def-Psi_u}
\end{equation}  
The convolution in \eqref{def-Psi_u} gives $-\nabla\cdot\Psi_u=u$ in distributions. Consequently, for smooth solutions, the nonlinearity in \eqref{eq:Smo} can equivalently be written as $-\nabla\cdot( u \Psi_u) = -\Psi_u \cdot\nabla u + u^2$. 

The system \eqref{eq:Smo} appears as a fundamental mathematical framework in many biological and astrophysical contexts. Here, $u(x,t)$ stands for the density of particles or cells and $\Psi_u$ is a self-interaction potential. In the two-dimensional case, it is used to model the so-called \textit{chemotaxis} phenomenon in biology first introduced by Patlak \cite{PATbmb53} and Keller-Segel \cite{KSjtb70} (see also \cite{KSjtb71a} \cite{KSjtb71b} for a derivation of a general model). In higher-dimensional cases, the system \eqref{eq:Smo} appears as a simplified model for self-gravitating matter in stellar dynamics; see for example, \cite{Warma92}, \cite{Wjam92},  \cite{SCPRSN02}, \cite{CSPRE11}  and \cite{DLMN13}.

\bigskip

\medskip

\paragraph{The Cauchy problem.}
The local Cauchy problem for \eqref{eq:Smo} can be solved in $L^\infty(\Rb^d)$ for the class of radially symmetric solutions; see for example, Karch-Suzuki \cite{KSAM11}, Souplet-Winkler \cite{SWCMP19}, Winkler \cite{Wom23}. Several works have investigated the Cauchy problem for the general model, including those by Masmoudi and Bedrossian \cite{BMARMA14} (see also \cite{BRBnon11, BRDCDS14, BCPDE15}) and Biler, Karch, and Pilarczyk \cite{BKPJDE19}, among others. In this paper, we work with initial datum $u(0) = u_0 \in L^\infty_\beta(\Rb^3)$ for $\beta > 1$ without assuming radial symmetry,  where $L^\infty_\beta(\Rb^3)$ is the Banach space endowed with the norm 
\begin{equation}\label{def:Linfbeta}
 \|f\|_{\beta, \infty}  = \operatorname*{ess\,sup}_{x \in \Rb^3} \langle x \rangle^\beta |f(x)| < +\infty,
 \end{equation}
and $\langle x \rangle = \sqrt{1 + |x|^2}$. The local Cauchy problem for \eqref{eq:Smo} can be solved in $L^\infty_\beta(\Rb^3)$ by a standard fixed-point argument (see Appendix \ref{ap:localCauchy}). Other spaces are possible, as in \cite{Sjmaa22} and the references therein.

\medskip
\paragraph{Singularity formation.} Owing to the singular nature of the Newtonian potential at the origin, the existence of finite-time blowup solutions and the mechanisms underlying singularity formation are delicate issues, which constitute the main focus of this paper. The Keller–Segel system \eqref{eq:Smo} has been the subject of extensive research over the past three decades. A central problem is to understand the possible geometries of finite-time singularity formation. We say that the solution $u$ blows up in finite time $T$ when
\[\limsup_{t\to T}\|u(t)\|_{L^\infty (\mathbb R^3)}=+\infty,\]
where $T$ is the blowup time; the blowup is of type I if $\sup\limits_{t < T}(T-t)\|u(t)\|_{L^\infty(\mathbb R^3)}< \infty$, and of type II otherwise. Rather than attempting an exhaustive review of the literature, we restrict our discussion to results concerning singularity theory that has several distinct regimes.

In two dimensions, the critical mass $8\pi$ and the stationary state  $Q(x) = \frac{8}{(1 + |x|^2)^2}$ play a central role in the blowup theory for \eqref{eq:Smo}. In particular, positive solutions with mass below $8\pi$ exist for all time and converge to forward self-similar profiles (see for example, \cite{CPZmjm04}, \cite{DNRjde98}, \cite{BDPjde06}, \cite{BKPJDE19}, \cite{BKZnonl15}, \cite{BCCjfa12}, \cite{HYnon24} and references therein). Solutions with mass $8\pi$ and finite second moment lead to concentration in infinite time \cite{BCMcpam08}, and constructive examples were provided in the works of \cite{DPDMWarma24, GMcpam18}. More recently, Buseghin and Collot \cite{BCarx2026a} proved the universal long-time concentration law for arbitrary critical $8\pi$-mass solutions with finite second moment, without a radial assumption. Their companion work \cite{BCarx2026b} assembles a complete
classification of the radial two-dimensional dynamics under a finite second-moment hypothesis. Solutions with mass above $8\pi$ blow up in finite time, and the blowup rate for the single bubble concentration is quantized in \cite{CGMNcpam21, CGMNapde22} (see also \cite{HVma96}, \cite{Vsiam02}, \cite{Sna07} and \cite{RSma14} for earlier results) with
\begin{equation}
\|u(t)\|_{L^\infty(\Rb^2)} \sim \left[ \begin{array}{ll}  c_0(T-t)^{-1} \exp (\sqrt{2 |\ln(T-t)|}), \\
c_\ell(u_0) (T-t)^{-\ell} |\ln (T-t)|^\frac{\ell + 1}{ \ell - 1}, \quad \ell \in \mathbb{N}, \ell\geq 2.
\end{array}      \right. 
\end{equation}
The construction of nonradial type II dynamics by
Collot, Ghoul, Masmoudi and Nguyen and the later construction of a
collision of two collapsing solitons show that symmetry-breaking
phenomena can arise through concentration and interaction of
stationary states \cite{CGMNcpam21, CGMNapde22, CGMarx18}. A complementary gluing construction of finite-time blowup in the
planar problem was recently revisited by Buseghin, D\'avila, del Pino and Musso
\cite{BDPMaPDE26}. 

For $d\geq3$, there are explicit radial backward self-similar singularities whose stability has been studied by Collot and Zhang
\cite{CollotZhang2024}. An earlier stability result was obtained by Glogic and Sch\"orkhuber \cite{GSarma24} for dimension three. See also the recent work of Li and Zhou \cite{LiZhou2025} for nonradial stability and \cite{HMVjcam98}, \cite{Sfe05}, \cite{GMSarma11}, \cite{SWCMP19} concerning radial self-similar solutions.   Nguyen, Wang and Zhang \cite{NWZjde26} later constructed infinitely many
radial backward self-similar profiles with oscillating behavior for $3\leq d\leq9$.
In our earlier work \cite{NNZapde25}, we constructed type I-log
blowup solutions in dimensions three and four, using the radial
partial-mass formulation to obtain precise asymptotic behaviors of the solution with the final profile
\begin{equation}\label{eq:radialcontrast}
u^*_{\mathrm{rad}}(x)\sim c_3\frac{|\log|x||^{1/3}}{|x|^2}
\qquad (|x|\to0),\qquad c_3>0.
\end{equation}
We also have type II radial blowup solutions constructed in \cite{CGMNjfa23} (see an earlier formal analysis in \cite{HMVnonl97}, \cite{BCKSVnon99}), where the blowup is formed by a collapsing sphere to the origin in the spirit of blowup for the nonlinear Schr\"odinger equation \cite{MRSduke14}. In higher dimensions $d\geq11$, Hou, Qin, Song and Wang \cite{HouQinSongWang2026} constructed a hierarchy of radial type II blowup regimes. There are nonradial singularities in three dimensions that have recently been
constructed, but with a different geometry and blowup type. Hou, Nguyen and Song \cite{HNSsiam26} obtained an axisymmetric type II
concentration along a ring. Buseghin, D\'avila, del Pino and Musso
\cite{BDPMjfa26} subsequently constructed type II solutions
concentrating along multiple rings. These works illustrate the diversity of singularity mechanisms; they do not produce the anisotropic type I point profile obtained below.

The purpose of this paper is to construct a three-dimensional type I
point blowup whose leading profile is not a function of $|x|$.
The singularity is selected by sixth-order neutral Hermite modes,
and its analysis is carried out directly for the full nonlocal
three-dimensional equation, without radial reduction.\\

\bigskip

\paragraph{Statement of the main result.} We establish the existence of a \textit{new nonradial} finite-time blowup
solution to the three-dimensional Keller-Segel system, stated as follows.
\begin{theorem}\label{Theorem-main-result} For every $\eta \in (0,1/2)$, there exists a nonradial initial datum $u_0 \in L^\infty_{2 - \eta}(\mathbb{R}^3)$ such that the corresponding solution to system \eqref{eq:Smo} blows up in finite time $T<\infty$ only at the origin and admits the following asymptotic dynamics.
\begin{itemize}
    \item[\textup{(i) (Inner expansion)}]
\begin{equation}
   u\left (y\sqrt{T-t},t\right )=\frac{1}{(T-t)}\left [1 -  \frac{9\mathbf{b}}{|\log (T-t) |}\sum_{i = 1}^3 h_6(y_i \sqrt{2\alpha}) +o_{t \to T}\left (\frac{1}{|\log(T-t)|}\right )\right ]
\end{equation}
   where the convergence holds on any compact sets $\{|y|\leq C\}$, $h_6$ is the Hermite's polynomial of degree $6$ solving
$\pa_\zeta^2 h_6(\zeta) - \frac{1}{2}\zeta \pa_\zeta h_6(\zeta) = - \frac{3}{2} h_6(\zeta)$, $\alpha=\frac{1}{6}$ and $\mathbf{b}=\frac{1}{9\times 30400}$.
\item[\textup{(ii) (Intermediate profile)}] Let $Z=\frac{Y}{|\log(T-t)|}$, $Y=\sum_{i=1}^{3}y_i^6$  and $Q$ be a positive function defined by 
\[\frac{1/3-Q(Z)}{Q^3(Z)} =\mathbf{b} Z.\]
   Let  $\Wc(\xi) = 3Q(Z) + 6ZQ'(Z)$, then 

   \begin{equation}  \sup_{y\in \Rb^3}\left |(T-t)u(y\sqrt{T-t},t)-\Wc\left (\frac{Y}{|\log(T-t)|}\right ) \right | \to 0 \mbox{ as }t\to T. 
\end{equation}

   \item[\textup{(iii) (Final profile)}] There exists $u^*\in \mathcal C(\mathbb R^3\setminus{0})$ such that $u(x,t)\to u^*(x)$ as $t\to T$ uniformly on compact sets of $\mathbb R^3\setminus 0$, where
   \begin{equation}\label{final-profile}
       u^{*}(x)\sim  \left (\frac{|\log(|X|)|}{9\mathbf{b}|X|}\right )^{1/3}\mbox{   and  } X=\sum_{i=1}^{3} x_i^6.
   \end{equation}
   
\end{itemize}
    
\end{theorem}

\paragraph{Comments on the result.} $\;\;$\\
\textit{1. An explicit anisotropic point singularity.}
The feature distinguishing the theorem from radial type I-log
constructions is the dependence of the final profile on
$X=x_1^6+x_2^6+x_3^6$. Writing $x=r\theta$, $|\theta|=1$, and
$A(\theta)=\theta_1^6+\theta_2^6+\theta_3^6$, we have
$X=r^6A(\theta)$, and hence \eqref{final-profile} gives
\begin{equation}\label{eq:angularamplitude}
u^*(r\theta)\sim
\left(\frac{2}{3\mathbf b}\right)^{1/3}
A(\theta)^{-1/3}\frac{|\log r|^{1/3}}{r^2},
\qquad r\downarrow0.
\end{equation}
In particular, $A$ is not constant on the unit sphere:
$A(1,0,0)=1$, whereas
$A((1,1,1)/\sqrt3)=1/9$.
Thus the angular dependence survives at leading order and cannot
be removed by a rotation. The singularity is concentrated at a
single point, unlike the ring-concentration type II constructions
\cite{HNSsiam26}, \cite{BDPMjfa26}. \\

\noindent \textit{2. Relation with the radial type I-log construction.} The profile \eqref{eq:angularamplitude} has the same power-law
singularity and logarithmic exponent as \eqref{eq:radialcontrast}.
The similarity in rates should not obscure the difference in the
mechanism: the radial construction of \cite{NNZapde25} relies on
partial mass formulation that greatly simplifies the problem to a single equation of heat type, whereas here the anisotropic geometry emerges from
a coupled sixth-order spectral problem for the full equation. \\

\noindent \textit{3. Sixth-order profile selection.} The leading correction to the constant inner state belongs to the
sixth-order Hermite eigenspace. Its nonlinear interactions select
the polynomial $\sum_i y_i^6$ and the intermediate scale
$|y|\sim s^{1/6}$, or, in the original variables,
$|x|\sim\sqrt{T-t}\,|\log(T-t)|^{1/6}$.
The intermediate profile and its matching to the final singularity
are therefore tied to the neutral spectral dynamics. We remark that the computation of nonlinear projections onto the Hermite modes involves lengthy and intricate algebraic manipulations that are difficult to carry out by hand. To facilitate these computations, we use MATLAB's Symbolic Math Toolbox to derive high-order asymptotic expansions and obtain exact symbolic expressions for the leading-order nonlinear projection coefficients as in \eqref{sys:a123}. These computations play a crucial role in identifying the precise structure of the nonlinear blowup profile.\\

\noindent \textit{4. The nonlocal difficulty.} The absence of radial reduction requires simultaneous control of the Newtonian drift in the inner, intermediate and outer regions. We use a divergence-form refinement of the approximate solution, Hermite-mode decomposition, weighted energy estimates and outer Hermite-semigroup bounds. These lead to a finite-dimensional reduction and a topological selection of initial data. The restriction to coordinate reflections and permutations is used to simplify the spectral interactions; it does not impose radial symmetry. No stability assertion under arbitrary
nonsymmetric perturbations is made here. \\

\bigskip

\paragraph{Strategy of the proof.}\label{subsec:strategy}  We briefly indicate the main steps of the proof, while emphasizing the features specific to the nonradial setting.\\
\noindent \textit{1.Renormalization and formal profile.} We introduce the self-similar variables
\begin{equation}\label{eq:CPAMrenormalization}
s=-\log(T-t),\qquad y=\frac{x}{\sqrt{T-t}},\qquad
u(x,t)=\frac1{T-t}w(y,s).
\end{equation}
Then $w$ solves
\begin{equation}\label{eq:wys}
\partial_s w=\Delta w-\nabla\cdot(w\Psi_w)
-\frac12 y\cdot\nabla w-w,
\qquad -\nabla\cdot\Psi_w=w.
\end{equation}
We work in the class invariant under independent coordinate
reflections and coordinate permutations:
\begin{equation}\label{eq:invariance}
w(y_1,y_2,y_3,s)=w(\pm y_{\sigma(1)},\pm y_{\sigma(2)},
\pm y_{\sigma(3)},s),\qquad \sigma\in\mathfrak S_3.
\end{equation}
The linearization about the constant inner state has neutral
modes of degree six. Their projections yield the modulation
system \eqref{sys:a123} and determine the candidate anisotropic profile $\Wc$ of the divergence form \eqref{def:WcfromQ} through matching asymptotic expansions. \\

\noindent \textit{2. Refinement and spectral control.}
The first approximate profile alone does not provide sufficiently
small projections of the generated error onto the critical modes.
We therefore construct a correction adapted to the divergence
structure of the equation; see \eqref{def:varphiys_Xi}. The perturbation is decomposed into finitely many Hermite modes and a complementary component; see the decomposition \eqref{def:veptilde}. The finite-dimensional part is estimated directly through projection on corresponding eigenmodes; see Lemma \ref{lem:finitepart}, where several precise computations at the leading order are obtained using the MATLAB symbolic toolbox.  The infinite-dimensional complementary part is controlled through a spectral gap and an $L^2$-weighted energy estimate; see Lemma \ref{Lemma-energy-estimate}.\\

\noindent \textit{3. Intermediate and outer control.}
In the intermediate region we use weighted estimates adapted to
the profile $\Wc$; see \eqref{def:normb}. The transition errors are absorbed using the
hierarchy of the bootstrap bounds provided in Definition \ref{def:SA}; see Lemma \ref{Lem-energy-estimate}. The outer evolution is
controlled using the Hermite semigroup whose properties are well known; see Lemma \ref{lemm:semigroupH} and Lemma \ref{lemm:outer}.  We remark that the use of the Hermite semigroup greatly simplified the analysis in the outer region because the Newtonian field is nonlocal and the solution cannot be decoupled by a radial partial-mass identity. \\

\noindent \textit{4. Finite-dimensional reduction.}
Once the stable components and the outer region are controlled,
only finitely many mode coefficients can reach the boundary of
the bootstrap set; see Proposition \ref{prop:bootstrapimproved}. A topological argument based on Brouwer's fixed point theorem then selects initial data for which the solution remains in the bootstrap regime (Definition \ref{def:SA}) for all time in the self-similar variables; see Proposition \ref{prop:trappedsol}. The solution in the bootstrap regime satisfies asymptotic behaviors as described in Theorem \ref{Theorem-main-result}. The final profile \eqref{final-profile} is obtained by a rescaling argument and the auxiliary function \eqref{def:auxfunc}. \\

\paragraph{Organization of the paper.} Section~2 derives the approximate anisotropic profile. Section~3 sets up the linearized equation and bootstrap regime. Section~4
establishes the nonlinear estimates, including the inner, intermediate and outer controls, and concludes with the finite-dimensional argument. The appendices collect the local Cauchy theory, auxiliary inequalities and symbolic MATLAB codes for verifications.\\

\paragraph{Notations.} Throughout this paper, we denote 
\begin{equation}\label{def:alphaxi}
    \alpha = \frac{1}{6}, \quad \xi = y s^{-\alpha}, \quad Y = \sum_{i=1}^3 y_i^6, \quad Z = \sum_{i = 1}^3 \xi_i^6 = \frac{Y}{s}.
\end{equation}
For any $n \in \mathbb{N}$, we define $\mathcal{I}_n$ and $\mathcal{N}_6$ by
\begin{equation} \label{def:In}
    \mathcal{I}_n = \{ (i,j,k) \in \mathbb{N}^3, \quad  i + j + k = n\}, \quad \mathcal{I}_{0,n} = \bigcup_{m = 0}^n \mathcal{I}_m,
\end{equation}
and 
\begin{equation} \label{def:N6}
    \mathcal{N}_6 = \{ (6,0,0), (0,6,0), (0,0,6)\}.
\end{equation}
For any $R > 0$, we denote by $\chi_{_R}$ the smooth cut-off function
\begin{equation}\label{def:chibar}
\chi_{_R}(\xi) = \chi\Big( \frac{|\xi|}{R} \Big),
\end{equation}
where 
$$\chi \in \Cc_c^\infty\big([0, \infty)\big), \quad 0 \leq \chi(r) \leq 1, \quad \chi(r) = \left\{  \begin{array}{ll} 1\;&\; \textup{for} \;\; r \in [0,1]\\
0 \;&\; \textup{for} \;\; r \geq 2. 
\end{array} \right.$$

\bigskip

\paragraph{Acknowledgment and Declaration.} T. T. Cao is supported by the National Foundation for Science and Technology Development of Vietnam under Grant 101.99-2025.44. V.T. Nguyen is supported by the National Science and Technology Council of Taiwan. A part of this work was done when V.T. Nguyen visited the Universit\'e Paris Dauphine in the summer of 2025, and he thanks the institution for its hospitality and support during his visit. H. Zaag is supported by the ERC Advanced Grant LFAG/266 “Singularities for waves and fluids”. H. Zaag and N. Nouaili thank NCTS (Taiwan) for their hospitality during the visit in the winter of 2026, when this work was concluded. The authors take full responsibility for the mathematical content, arguments, analytical framework, and proofs presented in this work. ChatGPT was used to assist with language editing, including spelling, grammar, and clarity of exposition. \\

\section{Derivation of an approximate non-radial blowup profile}

In this section, we perform a formal analysis based on spectral decomposition and matched asymptotic expansions to derive an approximate non-radial blowup profile. Upon determining the blowup profile, we will introduce a rigorous framework to construct a solution having such an asymptotic profile in the next section. The analysis is done through the self-similar variables, i.e. $(w, \Psi_w)$ solves the parabolic-elliptic system 
\begin{equation}\label{sys:wys}
\left\{
\begin{array}{rl}
\pa_s w &= \Delta w -  \nabla w \cdot \Psi_w + w^2  - \frac{1}{2}y . \nabla w - w,\\
0 &= \nabla \cdot  \Psi_w + w, 
\end{array}\right. \quad y \in \Rb^3, 
\end{equation}
Note that the system has a trivial solution $(\bar w, \Psi_{\bar w})  = \big(1, -\frac{y}{d}\big)$.  We are aware that $\bar w = 1$ does not belong to $L^\infty_\beta$ for any $\beta > 0$, however, we consider at this moment a formal approximation $w \approx 1$ and $\Psi_{\bar w} \approx -\frac{y}{d}$ on compact sets. We shall introduce a rigorous framework based on a cut-off function once the blowup profile is formally determined. 

A linearization of $(w, \Psi_w)$ around the trivial solution $(\bar w, \Psi_{\bar w})$, namely 
$$\tilde w = w - \bar w, \quad \Psi_{\tilde w} = \Psi_{w} - \Psi_{\bar w},$$
leads to the linearized equation 
 \begin{equation}\label{eq:qys}
\pa_s \tilde w = \big(\Hs_\alpha + \textup{Id}\big) \tilde w - \nabla\tilde w \cdot \Psi_{\tilde w} + {\tilde w}^2, \quad -\nabla \cdot \Psi_{\tilde w} = \tilde w,
\end{equation}
where $\alpha$ is defined in \eqref{def:alphaxi} and
\begin{equation}\label{def:Hsalpha}
\Hs_\alpha = \Delta - \alpha \; y.\nabla\;.
\end{equation}
\paragraph{Spectral properties of the linearized operator:} $\Hs_\alpha$ is a self-adjoint operator in $L^2_\omega(\Rb^d)$ with the weight function $\omega(y) = e^{-\alpha|y|^2/2}$. Its spectrum is discrete 
\begin{equation}\label{def:specHs_alpha}
\textup{spec}(\Hs_\alpha + \textup{Id}) = \big\{ 1 -  \alpha(i+j+k) , \quad  (i,j,k) \in \mathbb{N}^3\big\},
\end{equation}
and the eigenfunction $H_{ijk}$ is defined by 
\begin{equation}\label{def:Hijk}
H_{ijk}(y) = h_{i}(y_1 \sqrt{2 \alpha}) h_j(y_2 \sqrt {2\alpha}) h_{k}(y_3 \sqrt{2\alpha}),
\end{equation}
where $h_n$ is the Hermite's polynomial of degree $n$ that satisfies
\begin{equation} \label{eq:Hn}
 \pa_\zeta^2 h_n(\zeta) - \frac{1}{2}\zeta \pa_\zeta h_n(\zeta) = - \frac{n}{2} h_n(\zeta).
\end{equation}
In particular, we have the explicit formula 
\begin{equation} \label{def:hn}
h_n(\zeta) = \sum_{k = 0}^{\big[\frac{n}{2}\big]}  (-1)^k\frac{n!}{k! (n - 2k)!}\zeta^{n - 2k}.
\end{equation}
We note the identity 
\begin{equation} \label{def:hathn}
    \hat h_n(\zeta) = h_n(\zeta\sqrt{2\alpha}), \quad \pa_\zeta^2 \hat h_n(\zeta) - \alpha \zeta \pa_\zeta \hat h_n(\zeta) = -n \alpha \hat h_n(\zeta).
\end{equation}
 
\paragraph{Expansion in $L^2_\omega$:} We consider solutions $\tilde w(y,s) = \tilde w (y_1, y_2, y_3, s)$ that are symmetric along the $y_i$-axis, and invariant under the change \eqref{eq:invariance}. We then decompose $\tilde w(y,s)$ according to the eigenspace of $\Hs_\alpha + Id$ and assume that the null mode is dominant, namely that
\begin{align}
\tilde w(y,s) & = a_1(s)H_{222} + a_2(s)H_{42}+ a_3(s)H_6 := F, \label{def:etaF}
\end{align} 
where $H_{ijk}$ is defined by \eqref{def:Hijk} and 
\begin{align}
H_{42} &= H_{420} + H_{240} + H_{042} + H_{024} + H_{204} + H_{402}, \label{def:H42}\\
H_6 & = H_{600} + H_{060} + H_{006}. \label{def:H6}
\end{align}
Plugging \eqref{def:etaF} to the equation \eqref{eq:qys} and  projecting onto the three directions $H_{222}$, $H_{420}$ and $H_{600}$ yield the nonlinear ordinary differential system
\begin{align*}
&a_1' = \big \langle -\nabla F \cdot \Psi_F + F^2, H_{222}\big \rangle_{L^2_\omega} \| H_{222}\|^{-2}_{L^2_\omega},\\
 &a_2' = \big \langle -\nabla F \cdot \Psi_F + F^2, H_{420}\big \rangle_{L^2_\omega} \| H_{420}\|^{-2}_{L^2_\omega}\\
 &a_3' = \big \langle -\nabla F \cdot \Psi_F + F^2, H_{600}\big \rangle_{L^2_\omega} \| H_{600}\|^{-2}_{L^2_\omega}.
\end{align*}

\paragraph{Projection of the nonlinear term:} We first derive the formula of $\Psi_{H_{ijk}}$ in terms of $H_{ijk}$ for $i + j + k = n$. By definition, we have 
\begin{equation}
   - \nabla \cdot \Psi_{H_{ijk}} = H_{ijk} \quad \textup{and} \quad H_{ijk} = -\frac{1}{\alpha (3 + n)} \nabla. \Big( \nabla H_{ijk} - \alpha y H_{ijk}\Big), \label{def:Hijk_div} 
\end{equation}
from which we choose the following solution (a rigorous analysis will introduce a technical cutoff to have a unique solution)
\begin{equation}\label{id:PhiHijk}
\Psi_{H_{ijk}} = \frac{1}{\alpha(3 + n)} \big( \nabla H_{ijk} - \alpha y H_{ijk} \big) \quad \textup{for} \;\; i +j+k = n.
\end{equation}
Since $F$ is a linear combination of $H_{ijk}$ with $i+j+k = n$, we have by \eqref{id:PhiHijk}, 
\begin{equation}\label{eq:rePsiF}
\Psi_F = \frac{1}{(3 + n) \alpha}\big( \nabla F - \alpha yF \big) = \frac{1}{(3 + n) \alpha} \nabla (F \omega) \omega^{-1}. 
\end{equation}
We now simplify the projection of the nonlinear term so that we can easily implement its calculation with a symbolic calculation toolbox. We use integration by parts, the relation $-\nabla \cdot \Psi_F = F$ and \eqref{eq:rePsiF}, 
\begin{align*}
 \int \big(-\nabla F \cdot\Psi_F + F^2\big) H_{ijk} \omega & = \int F \Psi_F. \nabla\big(H_{ijk} \omega\big)\\
 & = \frac{1}{(3 + n) \alpha}\int F \nabla (F \omega).  \nabla\big(H_{ijk} \omega\big) \omega^{-1}\\
& = -\frac{1}{2(3 + n) \alpha}\int F^2 \nabla. \Big[ \nabla \big(H_{ijk} \omega\big) \omega^{-2}  \Big] \omega^2\\
& = -\frac{1}{2(3 + n) \alpha}\int F^2 \Big[ \Delta H_{ijk} - \alpha^2|y|^2H_{ijk} - 3 \alpha H_{ijk} \Big] \omega\\
& = -\frac{1}{2(3 + n)}\int F^2 \Big[ y.\nabla H_{ijk} - (n + 3 + \alpha |y|^2) H_{ijk} \Big] \omega.
\end{align*}
We make change of variable $z = y \sqrt{2\alpha}$ and end up with the formula for  $i + j + k = n \neq 0$,
\begin{equation}\label{eq:forProjHijk}
\int \big(-\nabla F \cdot\Psi_F + F^2\big) H_{ijk} \omega   = - \frac{1}{2(3 + n) } \frac{1}{(2\alpha)^{3/2}} \int F^2(z) G_{ijk}(z) e^{-|z|^2/4} dz 
\end{equation}
where 
$$G_{ijk}(z) = z \cdot \nabla H_{ijk}(z) - \big( n + 3 + |z|^2/2\big) H_{ijk}(z).$$
We note also that 
$$\|H_{ijk}\|_{L^2_\omega}^2 = \frac{1}{(2\alpha)^{3/2}}\int_{\Rb^3} H_{ijk}^2(z) e^{-|z|^2/4}dz.$$
We now take $n = 6$ and expand
$$F^2 = a_1^2 H_{222}^2 + a_2^2 H_{42}^2 + a_3^2 H_6^2 + 2a_1 a_2 H_{222}H_{42} + 2 a_1a_3 H_{222}H_{6} + 2 a_2a_3 H_{42} H_6.$$
We then implement a Matlab code to compute \eqref{eq:forProjHijk}, see Appendix \ref{ap:comNL}, resulting in the ordinary differential system 
\begin{align}
a_1' &= 768a_1^2  + 7680 a_2^2+ 7424a_1a_2 + 960a_3a_1,\nonumber \\
a_2' &= \frac{800}{9}a_1^2 + 7424 a_2^2 + \frac{4192}{9}a_1a_2 + \frac{160}{3}a_3a_1  + 13120 a_3 a_2, \label{sys:a123}\\
a_3'&= 30400a_3^2 +768a_2^2 + 640a_2a_3 + \frac{64}{9}a_1a_2,\nonumber
\end{align}
There are two exact nonzero solutions to the system \eqref{sys:a123} that decay to zero as $s \to \infty$,
\begin{equation}\label{sol:a123}
(a_1, a_2, a_3) = -\frac{1}{30400 s}(0,0, 1), \quad (a_1, a_2, a_3) = -\frac{1}{39360 s}(6,3,1).
\end{equation}
By definition of $H_{ijk}$, we note that with the second choice in \eqref{sol:a123}, we have for $y \gg 1$,
$$ 6H_{222} + 3H_{42} + H_6 = |y|^6 + \Oc(|y|^4),$$
hence, the linearized solution $\tilde w$, given by \eqref{eq:qys}, satisfy
$$ \tilde w(y,s) = - \frac{(2\alpha)^3}{39360}\frac{|y|^6}{s} + \Oc\left( \frac{|y|^4}{s}\right),$$
which gives the radial profile for which a rigorous construction has been done in our previous work \cite{NNZapde25}. In this work, we focus on the first choice in \eqref{sol:a123} which corresponds to a nonradial asymptotic profile 
\begin{equation}\label{eq:innerApp}
w(y,s) = 1 - \frac{1}{30400 s} H_6(y) + \Oc_{L^2_\omega}(s^{-2}),
\end{equation}
where $H_6$ is introduced in \eqref{def:H6}, and the convergence takes place in $L^2_\omega$ or uniformly in any compact sets of $\Rb^3$.\\

\paragraph{The nonradial profile:} By the definition of $h_6$ and equation \eqref{def:alphaxi}, the inner expansion suggests to look for a nonradial blowup profile of the form 
\begin{equation}
w(y,s) \sim \Wc(\xi) , \quad \Psi_w(y,s) \sim s^\alpha\Psi_\Wc(\xi), \quad  \xi =\frac{y}{s^{\alpha}}=\frac{x}{\sqrt{T-t}|\log (T-t)|^{\alpha}}.
\end{equation}
Plugging this ansatz into \eqref{eq:wys} and writing the nonlinear term in the divergence form $-\nabla w \cdot \Psi_w + w^2 = -\nabla \cdot(w \Psi_w)$ yield the following ODE system at the leading order
\begin{equation} \label{eq:Wc}
-\nabla \cdot \big( \Wc\Psi_\Wc\big)  - \frac 12 \xi.\nabla \Wc - \Wc = 0, \quad -\nabla \cdot \Psi_\Wc=  \Wc,
\end{equation}
where we specify the following condition
$$\Wc(0) = 1, \quad \lim_{|\xi| \to \pm \infty}\Wc(\xi) = 0.$$
Since the original problem has the divergence structure, we look for  a solution of the form
 \begin{equation}\label{def:WcfromQ}
     \Wc(\xi) = \nabla_\xi \cdot \big(\xi Q(Z)\big) = 3Q(Z) + 6Z Q'(Z):= \Lambda Q(Z), 
 \end{equation}
 with 
$$Z = \xi_1^6 + \xi_2^6 + \xi_3^6 = \frac{y^6_1 + y_2^6 + y_3^6}{s}  = \frac{Y}{s}.$$
From the equation $-\nabla \cdot \Psi_\Wc(\xi) = \Wc(\xi)$,  we get
\begin{equation}\label{def:PsiWc}
 - \Psi_\Wc(\xi) = \xi Q(Z), 
 \end{equation}
for which $Q$ solves the equation
\begin{equation}
0 = \nabla_\xi \cdot (\xi Q \Lambda Q) - \frac 12 \xi \cdot\nabla_\xi \Lambda Q - \Lambda Q = \frac{1}{2}\nabla_\xi \cdot \left[\xi \Big( 2 Q\Lambda Q - \Lambda Q + Q \Big)\right], \quad \forall \xi \in \Rb^3.
\end{equation}
We now choose $Q$ to be a solution of the equation 
\begin{equation} \label{eq:ODE_Q}
 2Q \Lambda Q - \Lambda Q +  Q =0, \quad \textup{hence,} \quad  3 Z Q' (2Q - 1) + Q(3Q - 1)= 0,
\end{equation}
subject to the boundary condition 
\begin{equation}\label{eq:BCforQ}
    Q(0) = \frac{1}{3}, \quad \lim_{Z \to \infty}Q(Z) = 0.
\end{equation}
\begin{lemma}[Derivation of the blowup profile] \label{lemm:solQ} There is a unique positive decreasing solution $Q(Z)$ to \eqref{eq:ODE_Q} with the boundary condition \eqref{eq:BCforQ}, namely 
\begin{equation}\label{eq:sol_Q}
Q(Z) > 0, \quad Q'(Z) < 0, \quad  \textup{for} \quad Z \in (0,\infty).
\end{equation}
In particular, $Q$ is given by
\begin{equation}\label{eq:formQ}
\mathbf{b} Z = \frac{1/3 - Q }{Q^3} \quad \textup{for any $\mathbf{b} > 0$}, 
\end{equation}
and admits the asymptotic behaviors
\begin{equation} \label{eq:QZat0}
   Q(Z) = \frac{1}{3} -\frac{\mathbf{b}}{3^3} Z + \frac{\mathbf{b}^2}{3^4}Z^2 + \Oc(Z^3)  \quad \textup{as} \quad  Z \to  0. 
\end{equation}
and 
\begin{equation} \label{eq:QZlarge}
Q(Z) = \frac{1}{(3 \mathbf{b})^\frac 13} Z^{-\frac{1}{3}} + \Oc(Z^{- \frac 23 })\quad \textup{as} \quad Z \to \infty.
\end{equation}
\end{lemma}
\begin{proof} For the positivity of $Q$, we argue by contradiction and assume there exists a first point $Z_* \in (0, \infty)$ such that $Q(Z_*) = 0$ and $Q(Z) > 0$ for $Z \in (0, Z_*)$. From the equation \eqref{eq:ODE_Q}, we have $0 = 3 Z_* Q'(Z_*) (2Q(Z_*) - 1) + Q(Z_*)(3Q(Z_*) - 1) = -3Z_* Q'(Z_*)$, which gives $Q'(Z_*) = 0$.  On the other hand, we have from \eqref{eq:ODE_Q} the equation $Q'(Z) = f(Q, Z)$, where $f(Q,Z) = \frac{Q(1 - 3Q)}{3Z (2Q - 1)}$ is a continuously differentiable function on $(Z_* - \delta, Z_* + \delta)$ for $\delta \ll 1$. By Cauchy-Lipschitz theorem, the solution $Q(Z)$ is necessarily monotonic on $(Z_* - \delta, Z_* + \delta)$, which implies that $Q'(Z_*) < 0$, thus, a contradiction follows. As for the decreasing of $Q$, we assume that there is a first point $\tilde{Z}$ such that $Q'(\tilde{Z}) = 0$ and $Q'(Z) < 0$ for all $Z \in (0, \tilde{Z})$, then the equation \eqref{eq:ODE_Q} gives either $Q(\tilde{Z}) = 0$ or $Q(\tilde{Z}) = 1/3$. The first case is not compatible with the strict positivity of $Q$, the latter implies $Q(Z) = Q(0) = \frac{1}{3}$ for all $Z \in (0, \tilde Z)$, hence, $Q'(Z) = 0$ for all $Z \in (0, \tilde{Z})$, a contradiction. 

Having \eqref{eq:sol_Q} implies that $Q(Z) \in (0, 1/3)$ for $Z \in (0, \infty)$, we then write $Z = Z(Q)$ and convert the equation \eqref{eq:ODE_Q} to the autonomous one
\begin{equation}\label{ode:Z}
\frac{d Z}{dQ}  + 3Z  \frac{ (2Q - 1)}{Q(3Q - 1)} = 0 \quad \textup{with} \quad  Z(1/3) = 0. 
\end{equation}
Using the identity $\int \frac{3(2x - 1)}{x(1 - 3x)} dx = -3\ln x + \ln (x - 1/3)$, we obtain the solution 
\begin{equation*}
\mathbf{b} Z = \frac{1/3 - Q }{Q^3} \quad \textup{for some constant of integration $\mathbf{b} \in \Rb$}. 
\end{equation*}
We impose the condition $\mathbf{b} > 0$ to have a regular smooth solution, hence obtain the formula \eqref{eq:formQ}. The asymptotic expansions \eqref{eq:QZat0} and \eqref{eq:QZlarge} are directly obtained from \eqref{eq:formQ} and the boundary condition \eqref{eq:BCforQ}. This concludes the proof of Lemma \ref{lemm:solQ}. 
\end{proof}

The value of $\mathbf{b}$ in \eqref{eq:formQ} is uniquely determined by matching asymptotic expansions as follows. By the expansion \eqref{eq:QZat0} and the relation $\Wc(\xi) = 3Q(Z) + 6Z\pa_ZQ(Z)$, we obtain for $|\xi| \ll 1$ (i.e. $|y| \ll s^\alpha$), 

\begin{align}
\Wc(\xi)& = 1 - \frac{\mathbf{b}}{3} Z + \frac{5\mathbf{b}^2}{3^3}Z^2 +  \Oc(Z^3)= 1 - \frac{\mathbf{b}}{3 s} Y + \frac{5\mathbf{b}^2}{3^3s^2}Y^2
+\Oc\big(Y^3 s^{-3} \big).\label{eq:Wexpansionat0}
\end{align}
Recall from \eqref{eq:innerApp}, \eqref{def:H6} and \eqref{def:Hijk}, we have the expansion
\begin{equation} \label{exp:wtmp}
    w(y,s) = 1 - \frac{1}{30400s }\sum_{i = 1}^3 h_6(y_i \sqrt{2\alpha}) + \Oc_{L^2_\omega}(s^{-2}),
\end{equation}
where $h_6$ is defined in \eqref{def:hn}, $h_6(x) = x^6 + \Oc(|x|^4)$ for $|x| \gg 1$. By matching the two asymptotic expansions \eqref{eq:Wexpansionat0} and \eqref{exp:wtmp} at the order $\Oc(1/s)$ for $1 \ll |y| \ll s^\alpha$, we uniquely determine the value of $\mathbf{b}$ as
\begin{equation}\label{def:Bconstant}
 \frac{\mathbf{b}}{3} = \frac{(2\alpha)^3}{30400}, \quad \textup{hence,} \quad \mathbf{b} = \frac{1}{9 \times 30400}. 
\end{equation}
In summary, we have derived the approximate blowup profile
\begin{align} \label{def:Wcxi}
w(y,s) &\approx \Wc(\xi) := \nabla_\xi \cdot(\xi Q(Z)) = 3Q(Z) + 6ZQ'(Z),\\
-\Psi_w(y,s) &\approx -s^{\alpha}\Psi_\Wc(\xi):= y Q(Z), \label{def:PsiWcxi}
\end{align}
where $Q$ is defined by \eqref{eq:formQ} with $\mathbf{b}$ being given in \eqref{def:Bconstant}.

\section{Linearized problem and bootstrap regime}
We formulate in this section a rigorous framework to justify the existence of blowup solutions to equation \eqref{eq:Smo} having the asymptotic profile $\Wc(\xi)$ that we have just derived in the previous section. In what follows, we recall
\begin{equation}
    \alpha = \frac{1}{6}, \quad \quad \xi = y s^{-\alpha}, \quad Z = \sum_{i =1}^3 \xi_i^6 = \frac{Y}{s}, \quad Y = \sum_{i = 1}^3 y_i^6,
\end{equation}
and $w(y,s)$ the solution to \eqref{eq:wys} which is invariant under the change \eqref{eq:invariance}. We introduce the renormalization in the blow-up variable 
\begin{equation}\label{def:vxiswys}
    v(\xi, s) = w(y,s), \quad \Psi_v(\xi, s) = s^{-\alpha} \Psi_w(y,s),
\end{equation}
where $v$ and $\Psi_v$ satisfy 
\begin{align} \label{eq:vxis}
    \pa_s v  = \frac{1}{s^{2\alpha}} \Delta v + \frac{\alpha}{s} \xi \cdot \nabla v - \frac{1}{2}\xi \cdot \nabla v - v - \nabla \cdot (v \Psi_v), \quad -\nabla \cdot \Psi_v = v. 
\end{align}

Throughout the paper, we use the convention that all differential operators are taken with respect to the current spatial variable (either $\xi$ or $y$), depending on the coordinate system. We will omit explicit reference to the underlying variable whenever there is no risk of confusion.

\medskip

We consider the linearization
\begin{equation}\label{def:vep1stdecomp}
v(\xi,s) = \Wc(\xi) + \vep(\xi,s),  \quad \Psi_v(\xi,s) = \Psi_{\Wc}(\xi) + \Psi_\vep(\xi,s).
\end{equation}
where $\Wc$ and $\Psi_\Wc$ are the approximate profiles defined in \eqref{def:Wcxi}. The equation for $\vep(\xi, s)$ reads as 
\begin{equation}\label{eq:vep}
\pa_s \vep = \frac{1}{s^{2\alpha}} \Delta \vep + \frac{\alpha}{s} \xi \cdot \nabla \vep + \As \vep - \nabla. \big( \vep \Psi_\vep \big) + E(\xi,s),
\end{equation}
where $\As$ is the first-order nonlocal operator 
\begin{align}\label{def:AA0s}
\As \vep &= - \frac{1}{2}\xi\cdot \nabla \vep - \vep  - \nabla \cdot ( \vep \Psi_\Wc + \Wc \Psi_\vep) \nonumber\\
& = -\Big(\frac{1}{2}\xi + \Psi_\Wc \Big)\cdot \nabla \vep -(1 - 2\Wc) \vep - \nabla \Wc \cdot \Psi_\vep := \As_0 \vep - \nabla \Wc \cdot \Psi_\vep.
\end{align}
and the generated error from \eqref{eq:Wc},
\begin{equation}\label{def:Exis}
E(\xi,s) =  \frac{1}{s^{2\alpha}} \Delta \Wc(\xi) + \frac{\alpha}{s} \xi. \nabla \Wc.
\end{equation}
We shall control $\vep(\xi,s)$ in three regions: the outer region $|\xi| \geq K$, the intermediate region $K s^{-\alpha} \leq |\xi| \leq 2K$ (i.e.  $K \leq |y| \leq 2K s^\alpha$), and the inner region $|y| \leq 2K$. Here, $K > 0$ is a fixed large constant
$$ K \gg 1.$$

\paragraph{The outer region $|\xi| \geq K$:} We define 
\begin{equation}\label{def:eps_ex}
\vep^\ex(\xi,s) = \vep(\xi,s) (1 - \cK(\xi)), 
\end{equation}
and write from \eqref{eq:vep} the equation for $\vep^\ex$,
\begin{equation} \label{eq:eps_ex}
\pa_s \vep^\ex = \frac{1}{s^{2\alpha}} \Delta \vep^\ex + \frac{\alpha}{s} \xi \cdot \nabla \vep^\ex + \As_0 \vep^\ex + F^{\ex}(\xi,s, \vep) + \Theta^{\ex}(\xi,s, \vep),
\end{equation}
where $\As_0$ is introduced in \eqref{def:AA0s}, 
\begin{align}
F^{\ex}(\xi, s, \vep) = \big(1 - \chi_{_K}(\xi)\big) \big(-\nabla \Wc \cdot \Psi_\vep - \nabla \cdot(\vep \Psi_\vep) + E(\xi, s) \big), \label{def:F_ex} \\
\Theta^{\ex}(\xi,s, \vep) = \frac{1}{s^{2\alpha}}\big( \vep \Delta\cK + 2\nabla \cK .\nabla \vep\big) + \Big( \frac{\alpha}{s}\xi - \frac{\xi}{2} - \Psi_\Wc \Big).\nabla \cK \vep. \label{def:Theta_ex}
\end{align}
Using a semigroup approach, we shall derive the bound $|\vep^\ex(\xi, s)| \lesssim s^{-2\alpha} \langle \xi \rangle^{-\frac{3}{2}}$, from which we get an estimate for the Poisson field $|\Psi_{\vep}(\xi,s)| \lesssim s^{-2\alpha} \langle \xi \rangle^{-\frac 14}$ (thanks to Lemma \ref{lemm:01}). We need to estimate the boundary term $\Theta^{\ex}$ whose support is located at $|\xi| \sim K$ (i.e., $|y| \sim Ks^\alpha$) to complete the outer control. We retrieve this information from the intermediate region, which we introduce in the following.\\

\paragraph{The intermediate region $K s^{-\alpha} \leq |\xi| \leq 2K$ (i.e. $K \leq |y| \leq 2K s^\alpha$):} We need to refine the approximate profile to improve the generated error in the intermediate region $|\xi| \sim 1$. For this purpose, we introduce the refined approximate profile
\begin{equation}\label{def:varphiys_Xi}
\varphi(y,s) = \Wc(\xi) +  \frac{\mathbf{b}}{s}\Xi(y,s), \quad \Xi(y,s) =  \nabla \cdot \Big[\tilde G_6(y)\chi(\xi)\Big], 
\end{equation}
where $\mathbf{b}$ is the matching constant given by \eqref{def:Bconstant}, $\chi(\xi)$ is the cutoff function defined as in \eqref{def:chibar}, and 
\begin{equation}\label{def:G6g6}
    \tilde G_6(y) =  \frac{1}{\alpha} \big(\nabla H_6(y) - \alpha y H_6(y) \big)  + \frac{1}{3^3} y Y,
\end{equation}
\begin{remark}[The correction $\Xi$]\it{
We recall from \eqref{def:Hijk_div} the identity $H_6 = -\frac{1}{9 \alpha}\nabla.\big(\nabla H_6 - \alpha y H_6\big)$ and $Y = \frac{1}{9}\nabla.(yY)$, from which we note that the small correction $\Xi$ is an approximation 
\begin{equation}
    \Xi(y) \approx -9H_6(y) + \frac{Y}{3} \quad \textup{for}\; |y| \lesssim s^\alpha. \label{def:Xiapp}
\end{equation}
We also recall from \eqref{eq:Wexpansionat0} that $\Wc(\xi) = 1 - \frac{\mathbf{b}}{3s} Y + \Oc(|Y|^2 s^{-2})$, so the full approximate solution behaves like 
$$ \varphi(y,s) \approx 1 - \frac{9\mathbf{b}}{s} H_6(y) \quad \textup{for} \; |y| \lesssim s^\alpha,$$
which is in agreement with inner expansion \eqref{eq:innerApp}. By taking $\Xi$ in the divergence form with compact support, we directly obtain from the definition $-\nabla. \Psi_\Xi = \Xi$ the identity
\begin{equation}\label{def:PsiG7Xi}
    \Psi_{\Xi}(y) = -\tilde G_6(y)\chi(\xi),
\end{equation}
which is convenient for several computations later on. }
\end{remark}

\noindent We then linearize 
\begin{equation}\label{def:vephat}
w(y,s) = \varphi(y,s) + q(y,s), \quad \Psi_w(y,s) = s^\alpha \Psi_\Wc(\xi) + \Psi_{\frac bs\Xi +q}(y,s),
\end{equation}
and note from \eqref{def:vxiswys}, \eqref{def:vep1stdecomp} and \eqref{def:varphiys_Xi} the relation 
\begin{equation}
    \vep(\xi,s) =\frac{\mathbf{b}}{s} \Xi(y,s) + q(y,s), \quad s^\alpha \Psi_\vep(\xi, s) = \frac{\mathbf{b}}{s} \Psi_{\Xi} + \Psi_q(y,s). 
    \end{equation}
The equation for $q$ reads as
\begin{equation}\label{eq:qys}
\pa_s q = \Ls q - \frac {\mathbf{b}}{s} L q -\nabla \cdot(q \Psi_{q}) + \hat E, \quad -\nabla \cdot \Psi_q = q,
\end{equation}
where $\Ls$ is the main linear term
\begin{align}
    \Ls q &= \Delta q - \frac 12 y \cdot \nabla q - q - \nabla \cdot (q s^\alpha\Psi_\Wc(\xi) + \Wc(\xi) \Psi_q),\label{def:Lsq}
\end{align}
and $L$ is the small linear term 
\begin{equation}\label{def:Lhat}
\begin{array}{ll}
L q &= \Psi_{\Xi}.\nabla q -2\Xi q + \nabla \Xi . \Psi_{q},
\end{array}
\end{equation}
and $\hat E$ is the generated error
\begin{equation}\label{def:Ehat}
\hat E =-\pa_s \Wc(\xi) +  \Delta_y \Wc(\xi)  + \frac{\mathbf{b}}{s^2}\Xi 
-\frac{\mathbf b}{s}\pa_s \Xi  +\frac {\mathbf{b}}{s} \Ls \Xi -\frac{\mathbf{b}^2}{s^2} \nabla_y.(\Xi \Psi_\Xi), 
\end{equation}
where $\Wc$ and $\Xi$ are introduced in \eqref{def:varphiys_Xi} and \eqref{def:Wcxi}.
\\
We control the solution in the intermediate region by the norm
\begin{equation}\label{def:normb}
\|q(s)\|_\flat^2 = \int_{\Rb^3} \big(1 - \cK (y)\big) \frac{|q (y,s)|^2}{|y|^{14}} \frac{dy}{|y|^2}.
\end{equation}
When performing an energy estimate to evaluate $\| q(s)\|_\flat$, we need information at the boundary $|y| \sim K$ due to the cut-off $(1 - \cK(y))$. This information can be obtained from the inner estimate that we introduce below.\\

\paragraph{The inner region $|y| \leq 2K$:} We recall from \eqref{eq:Wexpansionat0} and \eqref{def:PsiWc} the asymptotic behaviors of $\Wc(\xi) \approx 1$ and $s^\alpha \Psi_\Wc(\xi) \sim -\frac{y}{3}$ for $\xi \ll 1$, so the linearized operator $\Ls$ behaves like 
$$\Hs_\alpha + \textup{Id} = \Delta - \alpha y\cdot \nabla + \textup{Id},$$ 
whose spectral properties are well described in the previous section (see \eqref{def:specHs_alpha} and \eqref{def:Hijk}). Recall from \eqref{def:specHs_alpha}, we have a finite number of positive eigenvalues, then zero eigenvalues, and infinitely many negative ones. This suggests to make a further decomposition to achieve control of the remainder $q$ in this region. More precisely, we decompose
\begin{align}
q(y,s) &= \sum_{(i,j,k) \in \mathcal{I}_{0, 10} \setminus \mathcal{I}_6} q_{ijk}(s) \nabla .\big(\tilde G_{ijk}(y)\chi(\xi)\big) + \sum_{(i,j,k) \in \mathcal{I}_6} q_{ijk}(s) \nabla .\big(\tilde G_{ijk}(y)\chi(\xi)\big) + \tilde q(y,s)\nonumber\\
&= q_\dagger(y,s) + q_\natural(y,s) + \tilde q(y,s) = q_\Sigma(y,s) + \tilde q(y,s), \label{def:veptilde}
\end{align} 
where $ q_\Sigma = q_\dagger + q_\natural$, $\mathcal{I}_{0,10}$ and $\mathcal{I}_6$ are defined as in \eqref{def:In}, and 
\begin{equation} \label{def:Gijk}
    \tilde G_{ijk}(y) = -\frac{1}{\alpha(3+i+j+k)}\big(\nabla H_{ijk} - \alpha y H_{ijk}\big) \quad \textup{with} \;\; \nabla \cdot \tilde G_{ijk} = H_{ijk}.
\end{equation}
Since we are working on the class of solutions that are invariant under the change \eqref{eq:invariance}, the part $q_\natural(y,s)$ reduces to 
\begin{equation} \label{def:qnull6}
    q_\natural(y,s) = q_6(s) \nabla . \big(\tilde G_6(y)\chi(\xi)\big) + q_{42}(s)\nabla . \big(\tilde G_{42}(y)\chi(\xi)\big) + q_{222}(s) \nabla . \big(\tilde G_{222}(y)\chi(\xi)\big),
\end{equation}
where 
\begin{align*}
    \tilde G_6 &= \tilde G_{600} + \tilde G_{060} + \tilde G_{006}, \\
    \tilde G_{42} &= \tilde G_{420} + \tilde G_{402} + \tilde G_{240} + \tilde G_{204} + \tilde G_{024} + \tilde G_{042}.
\end{align*}
We do not need to specify the part $q_\dagger$, as it corresponds to the non-zero eigenmodes of $\Hs_\alpha + Id$, for which there is no need for a refinement. 

We note that $\tilde q$ enjoys the spectral gap from \eqref{def:specHs_alpha},
\begin{equation}\label{eq:spetralgap}
\big \langle (\Hs_\alpha + \textup{Id}) \tilde q, \tilde q \big \rangle_{L^2_\omega} \leq - \Big(1 - \kappa \Big) \|\tilde q\|^2_{L^2_\omega}, 
\end{equation}
for $\kappa > 0$ arbitrarily small. From \eqref{eq:qys}, we write
\begin{equation}\label{eq:veptil}
\pa_s \tilde q  = \Ls \tilde q + \tilde L \tilde q - \nabla .(\tilde q \Psi_{\tilde q})+ \tilde E,
\end{equation}
where 
\begin{align}
\tilde L \tilde q &= - \Psi_{\frac{\mathbf{b}}{s}\Xi + q_\Sigma}.\nabla \tilde q + 2\Big(\frac{\mathbf{b}}{s}\Xi + q_\Sigma\Big) \tilde q - \nabla. \Big[ \big(\frac{\mathbf{b}}{s}\Xi + q_\Sigma\big) \Psi_{\tilde q} \Big], \label{def:Ltil}\\
\tilde E &= \hat E(y,s) - \pa_s q_\Sigma + \Ls q_\Sigma - \frac{\mathbf{b}}{s}\nabla. \big(\Xi \Psi_{q_\Sigma} + q_\Sigma \Psi_\Xi\big) - \nabla.(q_\Sigma \Psi_{q_\Sigma}), \label{def:Etil}
\end{align}
with $E$ and $\Xi$ being introduced in \eqref{def:Exis} and \eqref{def:varphiys_Xi}. \\

\paragraph{Bootstrap regime:} Let $\vep$, $q$ and $\tilde q$ be introduced as in the decomposition \eqref{def:vep1stdecomp}, \eqref{def:vephat}, \eqref{def:veptilde}, and \eqref{def:qnull6}. We introduce the following bootstrap regime to fully control the solution to \eqref{eq:vep}.
\begin{definition}[Bootstrap regime] \label{def:SA} Let $\eta \in (0,1/2)$, $A > 1$ and $s > 1$, we define $\Sc_A(s)$ as the set of all functions $q \in L^\infty_{2-\eta}(\Rb^3)$ such that 
\begin{itemize}
 \item \textup{(Inner estimate) }
\begin{align}
&| q_{ijk}(s)| \leq As^{-2}, \qquad (i,j,k)\in \mathcal{I}_{0, 10} \setminus \mathcal{I}_6,  \label{est:bootstrap_qijk} \\
| q_{6}(s) &\leq A^2 s^{-2}\log s, \qquad |q_{42}(s)| \leq A^{\frac 32} s^{-2}, \qquad |q_{222}(s)| \leq A^{\frac 54} s^{-2}, \label{est:bootstrap_qijk6}\\
&\|\tilde{q}(s)\|_{L^2_\omega} \leq A s^{-3}, \label{est:bootstrapL2ome}
\end{align}
where $\mathcal{I}_{0,10}$ and $\mathcal{I}_6$ are introduced in \eqref{def:In},
\item \textup{(Intermediate estimate)}
\begin{equation}
j = 0,1,2, \quad \| |y|^j \nabla^j q(s)\|_\flat \leq A^{1 + j} s^{-\frac{3 + \alpha}2}, \label{est:bootstrap_int}
\end{equation}
\item \textup{(Outer estimate)}
\begin{equation}
\forall |\xi| \geq K, \quad | \vep(\xi, s)| \leq 
A^4s^{-2\alpha} |\xi|^{-2 + \eta}. \label{est:bootstrap_out}
\end{equation}
\end{itemize}
\end{definition}

\begin{lemma}[Properties of $\Sc_A(s)$] \label{lemm:propSA} Let $q(s) \in \Sc_A(s)$, we have 
\begin{itemize}
    \item \textup{(Pointwise estimate for $q$)} For all $y \in \Rb^3$, 
    \begin{align} \label{est:pointwise_qys}
        |q(y,s)| &\lesssim A^2 s^{-2} \big(\log s \; \langle y \rangle ^{6} + \langle y \rangle ^{11} \big)\mathbf{1}_{\{|y| \leq 2K\}} \nonumber\\
        & \qquad \qquad + A^3 s^{-\frac{3 - \alpha}{2}}|y|^7 \mathbf{1}_{\{2K \leq |y| \leq 2K s^\alpha\}} + A^4s^{-2\alpha} |\xi|^{-2 + \eta} \mathbf{1}_{\{|\xi| \geq 2K\}}.
    \end{align}
    In particular, we have
    \begin{equation} \label{est:roundbound_qys}
       \forall y \in \Rb^3, \quad  |q(y,s)| \lesssim A^4s^{-2\alpha}  \langle \xi \rangle^{-2+\eta}.
    \end{equation}
    \item \textup{(Pointwise estimate for $\Psi_q$)}
    \begin{equation} \label{est:pointwise_Psiqys}
        \forall y \in \Rb^3, \quad  |\Psi_{q}(y,s)| \lesssim A^4 s^{-\alpha} \langle \xi \rangle ^{-\sigma},
    \end{equation}
    for any $\sigma \in (0, 1 - \eta)$. 
\end{itemize}
\end{lemma}
\begin{proof} The bootstrap estimate \eqref{est:bootstrapL2ome} and the definition of $\omega$ implies the local $L^2$-norm $\|\tilde q(s)\|_{L^2(|y| \leq 2R)} \lesssim A s^{-3}$ for any $R > 0$. A standard parabolic regularity then yields the estimate $\sum_{k = 0}^2\| \nabla^k q(s)\|_{L^2(|y| \leq R)} \lesssim A s^{-3}$. By Sobolev, we obtain for any $R > 0$, say $R = 2K$, 
$$\|\tilde q(s)\|_{L^\infty(|y| \leq 2K)} \lesssim A s^{-3}.$$
From the decomposition \eqref{def:veptilde}, the definition \eqref{def:Hijk} and the bootstrap bounds \eqref{est:bootstrap_qijk}, \eqref{est:bootstrap_qijk6}, we estimate for $|y| \leq 2K$, 
\begin{align*}
    |q(y,s)| \lesssim \sum_{i+j+k \leq 11} |q_{ijk}(s) H_{ijk}(y)| + |\tilde q(y,s)| \lesssim A^2 s^{-2}\big(\log s \langle y \rangle^{6} +  \langle y \rangle^{11} \big). 
\end{align*}
For $|y| \geq 2K$, we have from \eqref{est:bootstrap_int} and Lemma \ref{lemm:Linfbound_qint} with $f = \frac{q}{|y|^7}$ the estimate 
$$\Big\| \frac{q(y,s)}{|y|^7} \Big\|^2_{L^\infty(|y| \geq 2K)} \lesssim  \sum_{k = 0}^2 \int_{|y| \geq 2K} \frac{|(y.\nabla)^k q(y,s) |^2}{|y|^{14}} \frac{dy}{|y|^2} \leq A^6 s^{-3 + \alpha}. $$
Hence, $|q(y,s)| \lesssim A^3 s^{-\frac{3 - \alpha}{2}} |y|^7$ for $|y| \geq 2K$, together with the fact that $|q(y,s)| = |\vep(\xi,s)| \leq A^4s^{-2\alpha} |\xi|^{-2 
+\eta}$ for $|\xi| \geq 2K$ from \eqref{est:bootstrap_out},  which concludes the proof of \eqref{est:pointwise_qys}. The estimate \eqref{est:roundbound_qys} is directly obtained from \eqref{est:pointwise_qys}.

As for \eqref{est:pointwise_Psiqys}, we let $\theta(\xi,s) = q(y,s)$ and $\Psi_\theta(\xi,s)$ solve $-\nabla \cdot \Psi_\theta(\xi,s) = \theta(\xi,s)$, where we have obtained the bound $|\theta(\xi,s)| = |q(y,s)| \lesssim A^4 s^{-2\alpha} \langle \xi \rangle^{-2 + \eta}$. We note the relation $\Psi_q(y,s) = s^\alpha \Psi_\theta(\xi,s)$, and use \eqref{est:roundbound_qys} and \eqref{est:pointwise_v} with $\beta = 2 - \eta \in (3/2, 2)$ to get 
$$\forall \xi \in \Rb^3, \quad  |\Psi_q(y, s)| = s^\alpha |\Psi_\theta(\xi,s)| \lesssim  s^\alpha \| \theta(s)\|_{L^\infty_{2 - \eta}}\langle \xi \rangle^{-\sigma} \lesssim A^4 s^{-\alpha} \langle \xi \rangle^{-\sigma}, $$
for any $\sigma \in (0, 1 - \eta)$. This ends the proof of Lemma \ref{lemm:propSA}. 
\end{proof}

\section{Control of the solution in the bootstrap regime}

\subsection{Decomposition of the Error}
 \begin{lemma}[Estimate of the generated error] \label{lemm:ErrorEst}$\quad$\\
 i) \textup{(Rough estimate of $E$)}
 \begin{equation}\label{est:Eround}
   \forall \xi \in \Rb^3, \quad  |E(\xi,s)| \lesssim s^{-2\alpha} \langle \xi \rangle^{-4} + s^{-1} \langle \xi \rangle^{-2}. 
 \end{equation}
 ii) \textup{(Decomposition of $\hat E$)}
\begin{equation}\label{dec:Ehatexpansion}
    \hat E(y,s) = \sum_{0 \leq i+j+k \leq 10} \hat E_{ijk}(s) H_{ijk}(y) + \hat R(y,s),
\end{equation}
 where 
 \begin{align}
     \sum_{0 \leq i+j+k \leq 10}|\hat E_{ijk}(s) | \lesssim s^{-2}, \quad \sum_{i+j+k = 6}|\hat E_{ijk}(s)| \lesssim s^{-3},\quad \|\hat R(s)\|_{L^2_\omega} \lesssim s^{-3}, \label{est:EhatinL2ome}
 \end{align}
 and 
 \begin{equation}
     \forall |y| \lesssim s^\alpha, \quad \sum_{k = 0}^2 |y|^k|\nabla \hat R(y,s)|^k \lesssim s^{-3} \langle y \rangle^{16}, \label{est:pointwiseR}
 \end{equation}
 and 
 \begin{equation}
     \sum_{k = 0}^2 \int_{|y| \geq 1} \frac{|y|^{2k} |\nabla \hat R(y,s)|^{2k}}{|y|^{14}} \frac{dy}{|y|^2} \lesssim s^{-3 + \alpha}. \label{est:normbofR}
 \end{equation}
 \end{lemma}
\begin{proof} i) Recall from \eqref{def:Wcxi} the identity $\Wc(\xi) = \nabla \cdot\big(\xi Q(Z)\big) = 3Q(Z) + 6Z\pa_ZQ(Z)$ and from \eqref{eq:QZat0}, \eqref{eq:QZlarge}, the bound $(Z \pa_Z)^j Q(Z) \lesssim \langle Z \rangle^{-\frac 13} \sim \langle \xi \rangle^{-2}$. We thus obtain $|\Delta \Wc(\xi)| \lesssim \langle \xi \rangle^{-4}$ and $|\xi. \nabla \Wc(\xi)| \lesssim \langle \xi \rangle^{-2}$. The estimate \eqref{est:Eround} then follows from the definition \eqref{def:Exis} of $E$.\\
ii) We recall from \eqref{def:Ehat} the expression for $\hat E$,
\begin{align*}
   \hat E =-\pa_s \Wc(\xi) +  \Delta_y \Wc(\xi) + \frac{\mathbf{b}}{s^2}\Xi - \frac{\mathbf b}{s}\pa_s \Xi +\frac {\mathbf{b}}{s} \Ls \Xi -\frac{\mathbf{b}^2}{s^2} \nabla_y.(\Xi \Psi_\Xi), 
\end{align*}
We now expand all the terms for $|y| \lesssim s^\alpha$ (i.e. $|\xi| \lesssim 1$) up to the precise order $s^{-2}$. Recall from \eqref{eq:Wexpansionat0}, we have for $|y| \lesssim s^\alpha$, 
\begin{align*}
    \Wc(\xi) &= 1 - \frac{\mathbf b}{3} \frac{Y}{s} + \frac{5 \mathbf b^2}{3^3} \frac{Y^2}{s^2} + \Oc(\langle y \rangle^{18}s^{-3}),\\
    -s^\alpha\Psi_\Wc(\xi) &= y Q(Z) = \frac{y}{3} - \frac{\mathbf b}{3^3} \frac{yY}{s} + \Oc(\langle y \rangle^{13}s^{-2}).
\end{align*}
We then compute using $y.\nabla_y Y = 6Y$ and $6\alpha = 1$,  
\begin{align*}
    -\pa_s \Wc(\xi) = \frac{\alpha}{s} y.\nabla_y \Wc(\xi) = - \frac{\mathbf{b} Y}{3s^2} + \Oc(\langle y \rangle^{12}s^{-3}),
\end{align*}
and using $\Delta_y Y = 30 \sum_{i=1}^3 y_i^4$ and $\Delta_y Y^2 = 60Y \sum_{i=1}^3 y_i^4 + 36 \sum_{i=1}^3 y_i^{10}$,
\begin{align*}
    \Delta_y \Wc(\xi) = -\frac{10 \mathbf b}{s} \sum_{i=1}^3 y_i^4 + \frac{20 \mathbf{b}^2}{9 s^2}\big(5Y \sum_{i=1}^3 y_i^4  + 6 \sum_{i = 1}^3 y_i^{10}\big) + \Oc(\langle y \rangle^{16} s^{-3}).
\end{align*}
From \eqref{def:varphiys_Xi} and \eqref{def:G6g6}, and $|\xi.\nabla_\xi \chi(\xi)| \lesssim \mathbf{1}_{\{|y| \sim s^{-\alpha}\}}$ and $|\pa_s \chi(\xi)| \lesssim s^{-1}|\xi.\nabla_\xi \chi(\xi)| \lesssim s^{-1}\mathbf{1}_{\{|y| \sim s^{-\alpha}\}}$, and $|-9H_6(y) + Y/3| = \Oc(|y|^4)$, we estimate for $|y| \lesssim s^\alpha$, 
\begin{align*}
     \frac{\mathbf{b}}{s^2}\Xi &= \frac{\mathbf{b}}{s^2} \big(\nabla. \tilde G_6 \chi(\xi) + \tilde G_6 .\nabla_y \chi(\xi) \big) = -\frac{\mathbf{b}}{s^2} \big( 9H_6 - \frac{Y}{3}\big)   + \Oc(|y|^{10} s^{-3} \mathbf{1}_{\{|y| \sim s^\alpha\}}),\\
-\frac{\mathbf b}{s}\pa_s \Xi &= -\frac{\mathbf b}{s} \nabla .(\tilde G_6 \pa_s \chi(\xi)) = \Oc(|y|^{4} s^{-2} \mathbf{1}_{\{|y| \sim s^\alpha\}}) = \Oc(|y|^{10} s^{-3}\mathbf{1}_{\{|y| \sim s^\alpha\}}).
\end{align*}
We recall from \eqref{def:PsiWc}, \eqref{eq:QZat0} 
and from \eqref{eq:Wexpansionat0} the approximations $-s^\alpha \Psi_\Wc(\xi) = yQ(Z) \sim \frac{y}{3}$ and $\Wc(\xi)  \sim 1$. We then rewrite \eqref{def:Lsq} applied to $\Xi$ as
\begin{align}
    \Ls \Xi &= (\Hs_\alpha + Id) \Xi -\big(s^\alpha \Psi_\Wc(\xi) + \frac{y}{3}\big).\nabla \Xi + 2(\Wc(\xi) - 1) \Xi - \nabla_y \Wc(\xi).\Psi_\Xi, \label{def:Ls_appr_Halpha}
\end{align}
Using $(\Hs_\alpha + Id)H_6 = 0$ and $(\Hs_\alpha + Id)Y = \Delta Y = 30 \sum_{i=1}^3y_i^4$ and $\Xi = (-9 H_6 + Y/3)\chi(\xi) + \tilde G_6 . \nabla_y \chi(\xi)$ yield the expansion for $|y| \lesssim s^\alpha$,
\begin{align*}
    (\Hs_\alpha + Id) \Xi &= (\Hs_\alpha + Id) \Big[(-9 H_6 + Y/3) \chi(\xi) + \tilde G_6 . \nabla_y \chi(\xi) \Big]\\
    & = 10 \sum_{i = 1}^3 y_i^4 + \Oc(|y|^4 \mathbf{1}_{\{|y| \sim s^\alpha \}} ) = 10 \sum_{i = 1}^3 y_i^4 + \Oc(s^{-2}|y|^{16} \mathbf{1}_{\{|y| \sim s^\alpha \}}).
\end{align*}
From \eqref{eq:QZat0} and \eqref{eq:Wexpansionat0}, we have the expansions for $|y| \lesssim s^\alpha$, 
\begin{align*}
&-\big(s^\alpha\Psi_\Wc(\xi) + \frac{y}{3}\big) = - \big(y Q(Z) + \frac{y}{3}\big) =  - \frac{\mathbf{b}}{3^3s}yY + \Oc(\langle y \rangle^{13}s^{-2}),\\
& \qquad \quad  \Wc(\xi) - 1 =  -\frac{\mathbf{b}}{3 s}Y + \Oc(\langle y \rangle^{12} s^{-2}).
\end{align*}
From \eqref{def:Xiapp}, we note that $\Xi = (-9 H_6 + Y/3)\chi(\xi) + \Oc(|\tilde G_6. \nabla \chi(\xi)|) = (-9 H_6 + Y/3)\chi(\xi) + \Oc(|y|^4 \mathbf{1}_{\{|y| \sim s^\alpha\}})$, we then have
\begin{align*}
    -\big(s^\alpha \Psi_\Wc(\xi) + \frac{y}{3}\big).\nabla \Xi & + 2(\Wc(\xi) - 1)\Xi =  - \frac{\mathbf{b}}{3s}Y \Big(\frac{1}{9} y.\nabla \Xi + 2\Xi\Big) + \Oc(\langle y \rangle ^{16} s^{-2})\\
    & = \frac{\mathbf{b}}{3s}Y (y.\nabla +18) (H_6 - Y/27) + \Oc(\langle y \rangle ^{16} s^{-2}).
    \end{align*}
From \eqref{def:PsiG7Xi}, \eqref{def:Wcxi} and \eqref{eq:Wexpansionat0}, we have 
\begin{align*}
    &- \nabla_y \Wc(\xi) \cdot \Psi_\Xi(\xi) = -\frac{\mathbf{b}}{3s} \nabla Y. \tilde G_6 + \Oc(\langle y \rangle^{16} s^{-2}), \\
    &-\nabla.(\Xi \Psi_\Xi) = \nabla.(\Xi \tilde G_6) + \Oc(|y|^{10} s^{-2} \mathbf{1}_{|y| \sim s^\alpha}).
    \end{align*}
A collection of all the above expansions yields the cancellation of the terms of order $\Oc(s^{-1})$, which leads to the following: 
\begin{align} \label{eq:expansionEhat}
    \hat E(y,s)  = \frac{\mathbf{b}}{s^2}\big( -9H_6 + \mathbf{b}\mathcal{P}_{10}(y)\big) + \Oc(\langle y \rangle^{16}s^{-3}), \quad \forall |y| \lesssim s^\alpha,
\end{align}
where $\mathcal{P}_{10}$ is the polynomial of degree $10$, 
\begin{align}
    \mathcal{P}_{10}(y) =  \frac{100 Y}{9} \sum_{i=1}^3 y_i^4 + \frac{40}{3} \sum_{i = 1}^3 y_i^{10} & + \frac{Y}{3}(y.\nabla + 18)\Big( H_6 - \frac{Y}{3^3}\Big) - \frac{1}{3}\nabla Y . \tilde G_6 + \nabla.(\Xi \tilde G_6). \label{def:P10}
\end{align}
The $L^2_\omega$-projection of $\mathcal{P}_{10}$ on $H_{ijk}$ is obviously of order $\Oc(1)$. We note that $\mathcal{P}_{10}$ is symmetric (and even) along the axis $y_i$, hence, the projection of $\mathcal{P}_{10}$ on the eigenmode $H_{ijk}$ for $i + j + k \geq 11$ or $(i,j,k)$ with either $i$ or $j$ or $k$ odd integer is obviously zero.  Since $\mathcal{P}_{10}$ is symmetric along the axis $y_i$ and  we recall $H_{222}(y) = \hat h_2(y_1) \hat h_2(y_2) \hat h_2(y_3)$, by the orthogonality $\int_{\Rb} \hat h_4(x)\omega(x) dx = \int_{\Rb}\hat h_2(x)\omega(x)dx = 0$, we then obtain the cancellation
$$ \langle -9H_6 + \mathbf{b}\mathcal{P}_{10}, H_{222}\rangle_{L^2_\omega} = \mathbf{b} \langle \mathcal{P}_{10}, H_{222}\rangle_{L^2_\omega} = 0,$$
and the same reasoning yields the cancellation,
$$ \langle -9H_6 + \mathbf{b}\mathcal{P}_{10}, H_{42}\rangle_{L^2_\omega} = \mathbf{b} \langle \mathcal{P}_{10}, H_{42}\rangle_{L^2_\omega} = 0.$$
A symbolic computation in Matlab (see Appendix \ref{ap:projEonH6}) and using $\mathbf{b} = \frac{1}{9 \times 30400}$ gives 
\begin{equation} \label{id:H6P10onH6}
    \langle -9H_6 + \mathbf{b}\mathcal{P}_{10}, H_6 \rangle_{L^2_\omega} = 14929920 \sqrt{12} \pi^{3/2}(273600\times \mathbf{b} - 1) = 0.
\end{equation}
This completes the proof of \eqref{est:EhatinL2ome}. The pointwise estimate \eqref{est:pointwiseR} is directly obtained by \eqref{eq:expansionEhat}. As for \eqref{est:normbofR}, we split the integral into two parts $1 \leq |y| \leq 2s^\alpha$ and $|y| \geq 2 s^\alpha$, and use the pointwise estimate \eqref{est:pointwiseR} for the first part, and \eqref{est:Eround} for the second part (since $\Xi = 0$ for $|y| \geq 2 s^\alpha$, so $\hat R(y,s) = E(y,s)$ on $|y| \geq 2 s^\alpha$). This completes the proof of Lemma \ref{lemm:ErrorEst}. 
\end{proof}

\subsection{Inner estimate}

\begin{lemma}[Finite-dimensional part] \label{lem:finitepart} Assume $q(s) \in \Sc_A(s)$ for $s \in [s_0, s_1]$,  then $\tilde E$ defined in \eqref{def:Etil} admits the decomposition for all $s \in [s_0, s_1]$:
\begin{align}
    \tilde E(y,s) &= \sum_{(i,j,k) \in \mathcal{I}_{0,10}\setminus \mathcal{I}_6} \Big[ - q_{ijk}'(s) + \big(1 - \alpha(i+j+k)\big)q_{ijk}(s) + \Oc(s^{-2}) \Big]H_{ijk}(y) \nonumber \\
    & + \Big[ - q_6'(s) - \frac{2}{s}q_6 - \frac{5760 \; \mathbf{b}}{s}(q_{42} + q_{222}) + \Oc(s^{-1}\mathcal{D}(s)) \Big]H_{6}(y) \nonumber\\ 
    & + \Big[ - q_{42}'(s) - \frac{\mathbf{b}}{s}(118080 \; q_{42} + 480 \; q_{222}) + \Oc(s^{-1}\mathcal{D}(s)) \Big]H_{42}(y) \nonumber\\ 
    & + \big[-q_{222}'(s) - \frac{8640 \; \mathbf{b}}{s}   q_{222} + \Oc(s^{-1}\mathcal{D}(s)) \big] H_{222}(y) + \tilde R(y,s),
\end{align}
where $\mathcal{D}(s)  =\sum\limits_{(i,j,k) \in \mathcal{I}_{0,10}\setminus \mathcal{I}_6} |q_{ijk}(s)| = \Oc(A s^{-2})$, $\mathbf{b}$ is defined by \eqref{def:Bconstant} and 
$$\|\tilde R(s)\|_{L^2_\omega} = \Oc(s^{-3}).$$
\end{lemma}
\begin{proof} We recall from \eqref{def:Gijk}, 
\begin{align}
\nabla_y.\big(\tilde G_{ijk}(y) \chi(\xi)\big) &= \nabla_y. \tilde G_{ijk}(y) \chi(\xi) + \tilde G_{ijk}(y). \nabla_y \chi(\xi)\nonumber\\
& = H_{ijk}(y) \chi(\xi) + \Oc\big(\langle y \rangle^{i+j+k} \mathbf{1}_{\{|y| \sim s^\alpha\}}\big) \nonumber\\
& = H_{ijk}(y) + \Oc\big(\langle y \rangle^{i+j+k} \mathbf{1}_{\{|y| \gtrsim s^\alpha\}}\big),\label{esti:gradGijk}
\end{align}
and from $|\pa_s \chi(\xi)| \lesssim s^{-1} |\xi \nabla_\xi \chi(\xi)| \lesssim s^{-1}\mathbf{1}_{\{|y| \sim s^\alpha\}}$,
\begin{align*}
\pa_s\nabla_y.\big(\tilde G_{ijk}(y) \chi(\xi)\big) &= \nabla_y. \big(\tilde G_{ijk}(y) \pa_s\chi(\xi) \big) = \Oc(s^{-1}\langle y \rangle^{i+j+k} \mathbf{1}_{\{|y| \sim s^\alpha\}}.
\end{align*}
Using $\int_{|y| \sim s^\alpha} \langle y \rangle ^m \omega(y)dy \lesssim e^{-\alpha s^{2\alpha}/4}\int_{|y| \sim s^\alpha}\langle y \rangle ^m \sqrt{\omega(y)}dy \lesssim e^{-\alpha s^{2\alpha}/4}$ for any $m \in \mathbb{N}$, we thus obtain 
\begin{align*}
    -\pa_s q_\Sigma(y,s) = -\pa_s\sum_{i+j+k = 0}^{11} q_{ijk}(s)\nabla.(\tilde G_{ijk}(y) \chi(\xi)) = \sum_{i+j+k = 0}^{11} q_{ijk}'(s) H_{ijk}(y) + \Oc_{L^2_\omega}\big(e^{-\alpha s^{2\alpha}/4}\big). 
\end{align*}
From \eqref{def:Ls_appr_Halpha} and $(\Hs_\alpha + Id) H_{ijk} = \big( 1 - \alpha(i+j+k)\big)H_{ijk}$, we write 
\begin{align*}
    \Ls q_\Sigma & - \frac{\mathbf{b}}{s}\nabla.\Big(\Xi \Psi_{q_\Sigma} + q_\Sigma \Psi_\Xi\Big) = (\Hs_\alpha + Id) q_\Sigma + S \\
    & \qquad = \sum_{i+j+k = 0}^{11}\Big[ \big(1 - \alpha(i+j+k)\big) q_{ijk}(s) + \frac{\langle S, H_{ijk} \rangle_{L^2_\omega}}{\|H_{ijk}\|^2_\omega}\Big] H_{ijk}(y)  + \Oc_{L^2_\omega}\big(e^{-\alpha s^{2\alpha}/4}\big),
\end{align*}
where 
\begin{align*} S & = -\big(s^\alpha \Psi_\Wc(\xi) + \frac{y}{3}\big).\nabla q_\Sigma + 2(\Wc(\xi) - 1) q_\Sigma - \nabla_y \Wc(\xi).\Psi_{q_\Sigma} - \frac{\mathbf{b}}{s}\nabla.\Big(\Xi \Psi_{q_\Sigma} + q_\Sigma \Psi_\Xi\Big)\\
& = -\big (s^\alpha \Psi_\Wc(\xi) + \frac{y}{3}+\frac{\mathbf{b}}{s}\Psi_{\Xi}\big ). \nabla q_{\Sigma} + 2 \left (\Wc -1+\frac{\mathbf{b}}{s}\Xi \right )q_{\Sigma} -\nabla_y( \Wc(\xi)+\frac {\mathbf{b}} s \Xi).\Psi_{q_{\Sigma}}.
\end{align*}
From \eqref{eq:QZat0}, \eqref{eq:Wexpansionat0} and the definition \eqref{def:varphiys_Xi} of $\Xi$, we have for $|y| \lesssim s^{\alpha}$,
\begin{align*}
-\big (s^\alpha \Psi_\Wc(\xi) + \frac{y}{3}+\frac{\mathbf{b}}{s}\Psi_{\Xi}\big ) &= \frac{\mathbf{b}}{ \alpha s} \big( \nabla H_6 - \alpha y H_6 \big) + \Oc\big(|y|^{-7}s^{-1} \mathbf{1}_{\{|y| \geq s^{\alpha}\}} + |y|^{10}s^{-2} \mathbf{1}_{\{|y| \sim s^\alpha\}} \big), \\
2(\Wc(\xi) - 1) + \frac{2 \mathbf{b}}{s}\Xi &= -\frac{18 \mathbf{b}}{s} H_6 + \Oc(|y|^{10} s^{-2} \mathbf{1}_{\{|y| \sim s^\alpha\}}), \\
-\nabla_y( \Wc(\xi)+\frac {\mathbf{b}} s \Xi) &=  \frac{9 \mathbf{b}}{s} \nabla H_6 + \Oc\big( \langle y \rangle^{11}s^{-2} + |y|^{10} s^{-2} \mathbf{1}_{\{|y| \sim s^\alpha\}}\big).
\end{align*}
Substituting these expansions, $q_\natural = \sum_{0 \leq i + j + k \leq 11} q_{ijk}\nabla.(\tilde G_{ijk} \chi(\xi))$ and $\Psi_{q_\natural} = - \sum_{0 \leq i+j+k \leq 11} q_{ijk} \tilde G_{ijk}\chi(\xi)$, where $\tilde G_{ijk}$ is introduced in \eqref{def:Gijk}, into the expression of $S$ yields 
\begin{align}
    S = \frac{\mathbf{b}}{s}\sum_{0 \leq i + j + k \leq 11} q_{ijk}(s) S_{ijk}(y) + \Oc_{L^2_\omega}\big(\sum_{0 \leq i + j + k \leq 11} \frac{|q_{ijk}(s)|}{s^2} \big),
\end{align}
where 
\begin{equation}\label{def:Sijk}
S_{ijk} = \frac{1}{\alpha}(\nabla H_6 - \alpha y H_6). \nabla H_{ijk} -  18 H_6 H_{ijk} - 9 \nabla H_6.\tilde G_{ijk}.
\end{equation}
From the bootstrap bounds \eqref{est:bootstrap_qijk}, \eqref{est:bootstrap_qijk6}, we have
$$ \forall (m,n,l)\in \mathbb{N}^3, \quad  |\langle S, H_{mnl} \rangle_{L^2_\omega}| \lesssim \sum_{0 \leq m + n + l \leq 11}\frac{|q_{mnl}(s)|}{s} \lesssim \frac{A^2 \log s}{s^3}.$$
For the projection of $S$ on $H_{mnl}$ with $m + n + l = 6$, we need a refinement by using the bootstrap \eqref{est:bootstrap_qijk},  
\begin{align*} \langle S, H_{mnl} \rangle_{L^2_\omega} &= \frac{\mathbf{b}}{s}\sum_{i + j + k = 6} q_{ijk} \langle S_{ijk}, H_{mnl}\rangle_{L^2_\omega} + \Oc\Big( \sum_{(i,j,k)\in \mathcal{I}_{0,10} \setminus \mathcal{I}_6} \frac{|q_{ijk}(s)|}{s}\Big)
\end{align*}
From the definition of $\tilde G_{ijk}$ in \eqref{def:Gijk}, we have $\tilde G_{ijk} = -\frac{1}{9\alpha}(\nabla H_{ijk} - \alpha y H_{ijk})$ for $i+j+k = 6$, leading to the following simplification
\begin{equation}\label{def:Sijk6}
  S_{ijk} = \frac{2}{\alpha} \nabla H_6 . \nabla H_{ijk} - y.\nabla(H_6 H_{ijk}) - 18 H_6 H_{ijk}, \; \textup{for}\; i + j + k = 6.
 \end{equation}
Since we are working with the class of functions that are invariant under the change \eqref{eq:invariance}, we deduce 
$$S_\natural(y,s) = \sum_{i+j+k = 6} q_{ijk}(s)S_{ijk} := q_6(s)S_6(y) + q_{42}(s)S_{42}(y) + q_{222}(s)S_{222}(y),$$
where 
\begin{align*}
    S_{6} &= \frac{2}{\alpha} |\nabla H_6|^2 - y.\nabla(H_6^2) - 18 H_6^2,\\
    S_{42} &= \frac{2}{\alpha} \nabla H_6 . \nabla H_{42} - y.\nabla(H_6 H_{42}) - 18 H_6 H_{42}, \\
    S_{222} &= \frac{2}{\alpha} \nabla H_6 . \nabla H_{222} - y.\nabla(H_6 H_{222}) - 18 H_6 H_{222},
\end{align*}
and $H_6$ and $H_{42}$ are defined in \eqref{def:H6}, \eqref{def:H42}. 
Matlab symbolic is used to compute the exact projection of $S_\natural$ onto $H_6, H_{42}$ and $H_{222}$ (see Appendix \ref{ap:projSonHijk}), resulting in 
\begin{align}
    & \frac{\langle S_{\natural}, H_6\rangle_{L^2_\omega}}{\|H_6\|^2_{L^2_\omega}} = - 547200\;q_6 - 5760(q_{42} + q_{222}), \label{id:ProjSnonH6}\\
    & \frac{\langle S_{\natural}, H_{42}\rangle_{L^2_\omega}}{\|H_{42}\|^2_{L^2_\omega}} = - 118080 q_{42} - 480 q_{222},  \qquad  \frac{\langle S_{\natural}, H_{222}\rangle_{L^2_\omega}}{\|H_{222}\|^2_{L^2_\omega}} = -8640. \label{id:ProjSnonH42H222}
\end{align}
Using $\mathbf{b} = \frac{1}{9 \times 30400}$, we end up with 
\begin{align*}
    & \frac{\langle S, H_6\rangle_{L^2_\omega}}{\|H_6\|^2_{L^2_\omega}} = - \frac{2}{s}q_6 - \frac{5760 \mathbf{b}}{s}(q_{42} + q_{222}) + \Oc\Big( \sum_{(i,j,k)\in \mathcal{I}_{0,10} \setminus \mathcal{I}_6} \frac{|q_{ijk}(s)|}{s}\Big), \\
    & \frac{\langle S, H_{42}\rangle_{L^2_\omega}}{\|H_{42}\|^2_{L^2_\omega}} = - \frac{\mathbf{b}}{s}(118080 q_{42} + 480 q_{222}) + \Oc\Big( \sum_{(i,j,k)\in \mathcal{I}_{0,10} \setminus \mathcal{I}_6} \frac{|q_{ijk}(s)|}{s}\Big),\\
    & \frac{\langle S, H_{222}\rangle_{L^2_\omega}}{\|H_{222}\|^2_{L^2_\omega}} =  - \frac{8640 \mathbf{b}}{s}q_{222} + \Oc\Big( \sum_{(i,j,k)\in \mathcal{I}_{0,10} \setminus \mathcal{I}_6} \frac{|q_{ijk}(s)|}{s}\Big).
\end{align*}
From the bootstrap bounds \eqref{est:bootstrap_qijk} - \eqref{est:bootstrap_qijk6}, the projection of the nonlinear term $\nabla.(q_\Sigma \Psi_\Sigma)$ on $H_{ijk}$ is bounded by 
$$\langle \nabla.(q_\Sigma \Psi_\Sigma), H_{ijk} \rangle_{L^2_\omega} = \Oc(A^4 s^{-4}\log^2 s).$$
Collecting all these estimates and using \eqref{dec:Ehatexpansion}, \eqref{est:EhatinL2ome} into the expression \eqref{def:Etil} of $\tilde E$ yields the conclusion of Lemma \ref{lem:finitepart}.
\end{proof}

\subsection{$L^2_\omega$ - estimate}

In this section, we formulate the $L^2_\omega$ control of $\tilde q$. The spectral gap given by \eqref{eq:spetralgap} plays a key role in obtaining the bootstrap estimate \eqref{est:bootstrapL2ome}. We state the following
\begin{lemma}[Energy estimate in $L^2_\omega$.] \label{Lemma-energy-estimate} Let $A\geq 1$ and $s \geq s_0(A)\gg 1$ and $q(s)\in \Sc(s)$, there exists $\delta>0$ such that
\begin{equation}
    \frac{d}{ds}\|\tilde q\|^2_{L^2_\omega}\leq -\delta\|\tilde q\|^2_{L^2_\omega}+C s^{-6},
\end{equation}
    where $C$ is independent of $A$.
\end{lemma}

\begin{proof}
The result is obtained through a standard energy estimate in $L^2_\omega$ from equation \eqref{eq:veptil}. Let us first rewrite equation \eqref{eq:veptil} in the following way
\begin{equation}\label{equation-tildeq}
    \partial_s \tilde q= \Hc_\alpha \tilde q + \tilde \Vc \tilde q -\nabla\cdot(\tilde q\Psi_{\tilde q})+\tilde E
\end{equation}
$\tilde \Vc$ is a small first-order linear term, with
\begin{equation}
    \tilde \Vc \tilde q= \tilde V_1 \tilde q
  +\tilde V_2\cdot \nabla \tilde q+ \tilde V_3 \cdot \Psi_{\tilde q},
\end{equation}
with
\begin{equation}
  \tilde V_1= 2(-1+\tilde \varphi),\;
  \tilde V_2= -\left (\frac 13 y+s^\alpha \Psi_{\tilde \varphi}\right ), \;  \tilde V_3 =-\nabla\left (\tilde \varphi\right ),
\end{equation}
 with $\tilde \varphi = \Wc+\frac bs \Xi+q_\Sigma$ and $\tilde E$ is the error term given by \eqref{def:Etil}. Note that from definition of \eqref{def:veptilde}, \eqref{def:PsiG7Xi}, \eqref{def:PsiWcxi} and \eqref{def:Gijk}, we have
 \[s^\alpha \Psi_{\tilde \varphi}=yQ(Z)+\frac{b}{s}\tilde{G_6}(y)\chi(\xi)+
 \sum_{(i,j,k) \in \mathcal{I}_{0, 10}}  q_{ijk}(s) \tilde G_{ijk}(y)\chi(\xi).\]

We consider the scalar product of \eqref{equation-tildeq} with $\tilde q$ in $L^2_\omega$. For $\kappa>0$, arbitrarily small, the spectral gap \eqref{eq:spetralgap} give

\[\frac{1}{2}\frac{d}{ds}\|\tilde q\|^2_{L^2_\omega}\leq -(1-\kappa)\|\tilde q\|^2_{L^2_\omega}+ \left < \tilde V\tilde L q-\nabla\cdot(\tilde q\Psi_{\tilde q})+\tilde E, \tilde q\right >_\omega.\]
Using the definition of $\tilde V$ and integration by parts yields

 \begin{align*}
    \langle \tilde V_1 \tilde q
  +\tilde V_2\cdot \nabla \tilde q,\tilde q \rangle_\omega &=2\int (-1+\tilde \varphi) \tilde q^2 \omega dy -\frac{1}{2}\int \left (\frac 13 y+s^\alpha \Psi_{\tilde \varphi}\right ) \cdot \nabla (\tilde q^2)\omega dy,\\
&= -\frac{3}{2} \|\tilde q\|_\omega^2+\int \left (\frac 32\tilde \varphi - \frac{\alpha}{3} |y|^2-\alpha s^\alpha (y\cdot \Psi_{\tilde\varphi})\right )\tilde q^2 \omega dy
   \end{align*}
  \begin{align*}
      \langle  \tilde V_3 \Psi_{\tilde q},\tilde q \rangle_\omega &=-\int \nabla (\tilde \varphi ) \Psi_{\tilde q} \tilde q \omega dy,\\
      &=\int \tilde\varphi
\Big[-\tilde q^2
+\Psi_{\tilde q}\cdot\nabla\tilde q
- 2\alpha\tilde q\,\Psi_{\tilde q}\cdot y
\Big]\omega dy.
  \end{align*}
  Then, we obtain
\begin{align*}
      \langle  \tilde V \tilde q,\tilde q \rangle_\omega &=-\frac{3}{2} \|\tilde q\|_\omega^2+\int \left (\frac 12\tilde \varphi +\alpha \tilde V_2\cdot y\right )\tilde q^2 \omega dy,\\
    &+ \int \tilde\varphi \Psi_{\tilde q}\cdot\nabla\tilde q\omega dy
- 2\int \tilde\varphi\alpha\tilde q\,\Psi_{\tilde q}\cdot y\omega dy.\\
&= -\frac{3}{2} \|\tilde q\|_\omega^2+ I+ II+III,
    \end{align*}
Using the bootstrap bound, we have the following rough estimates

\begin{align}\label{rough:esti-V123}
    |\tilde \varphi|+|\tilde V_2.y|\lesssim s^{-1}<y>^{C}, 
\end{align}
for some $C>0$. Let $0 < \zeta \ll 1$ be a fixed constant such that
\[\forall |y|\leq s^{\zeta},\; s^{-1}<y>^C\leq s^{-\zeta}.\]
Using the bootstrap bound \eqref{est:pointwise_qys}, we estimate the integral $I$ as follows:

\begin{align}\label{rough-estimate-I}
 I &\lesssim s^{-1}\int_{|y|\leq s^\zeta}<y>^C \tilde q^2\omega dy+A^6 s^{-3-\alpha} \int_{|y|\geq s^\zeta}<y>^C e^{-\alpha |y|^2},\\
&\lesssim s^{-\zeta} \|\tilde q\|^2_{L^2_{\omega}}+A^8 e^{-\eta s^{2\zeta}}, 
\end{align}
for some $\eta>0$. Let us focus on the second integral, using Cauchy-Schwarz
 \begin{align*} 
|II |\lesssim  |\int \tilde\varphi\nabla\tilde q\cdot \Psi_{\tilde q}\cdot y\omega dy|
 &\leq  \|\Psi_{\tilde q}\|_{L^2_\omega}\|\tilde \varphi \nabla\tilde q\|_{L^2_\omega}.
\end{align*}

In the following, we focus in the estimation $\|\Psi_{\tilde q}\|_{L^2_\omega}$. To do this, we use \eqref{def:Gijk}, i.e. $\nabla . \tilde G_{ijk} = H_{ijk}$ and the fact that $\{H_{ijk}\}_{i,j,k \in \mathbb{N}}$ forms a complete orthogonal basis in $L^2_\omega(\Rb^3)$ to write 
\begin{align*}
    q(y,s) &= \sum_{i,j,k} q_{ijk}(s) H_{ijk}(y) ( \chi(\xi) + (1 - \chi(\xi)))\\
    & = \sum_{i,j,k} q_{ijk}(s) \nabla . \tilde G_{ijk} \big(\chi(\xi) + (1 - \chi(\xi))\\
    & = \sum_{i,j,k} q_{ijk}(s) \Big[\nabla.( \tilde G_{ijk} \chi(\xi)) - \tilde G_{ijk} . \nabla_y \chi(\xi) + \nabla . \tilde G_{ijk} (1 - \chi(\xi)) \Big].
\end{align*}
From the decomposition \eqref{def:veptilde}, we then have 
\begin{align*}
    \tilde q(y,s) &= \sum_{i+j+k \geq 11} q_{ijk}(s) \nabla.(\tilde G_{ijk} \chi(\xi)) + \sum_{i,j,k} q_{ijk}(s) \big[ -\tilde G_{ijk}. \nabla_y \chi(\xi) + (1 - \chi(\xi))\nabla . \tilde G_{ijk} \big]\\
    &= \tilde q_a(y,s) +\tilde q_{b}(y,s). 
\end{align*}
  Then, we have
\begin{align*}
  \Psi_{\tilde q}&= \Psi_{\tilde q_a}+\Psi_{\tilde q_{b}},\\ 
&= \sum_{i+j+k \geq 11} q_{ijk}(s) \tilde G_{ijk} \chi(\xi) + \Psi_{\tilde q_{b}},
  \end{align*}
  Then, using \eqref{def:Gijk}, i.e. $G_{ijk} =-\frac{1}{\alpha(3+i+j+k)}\nabla( H_{ijk}\omega)\omega^{-1}$ and integration by parts

  \begin{align*}
\|  \Psi_{\tilde q_a}\|_{L^2_\omega}^2&=\sum_{i+j+k \geq 11}\int q_{ijk}(s) \tilde G_{ijk} \chi(\xi) \Psi_{\tilde q_a}\omega dy\\
&=\sum_{i+j+k \geq 11} q_{ijk}(s) \frac{1}{\alpha(3+i+j+k)}\left [\int H_{ijk} \chi(\xi) \tilde q_a\omega dy+ \int  H_{ijk} \nabla \chi\cdot\Psi_{\tilde q_a}\omega dy \right ]\\
&\leq \frac{1}{14 \alpha} \|\tilde q\|_{L^2_\omega}^2+\left | \sum_{i+j+k \geq 11} q_{ijk}(s) \frac{1}{\alpha(3+i+j+k)}\left [\int H_{ijk}( \chi(\xi)-1) \tilde q_a\omega dy+ \int  H_{ijk} \nabla \chi\cdot\Psi_{\tilde q_a}\omega dy \right ]\right |\\
&\leq \frac{1}{14 \alpha} \|\tilde q\|_{L^2_\omega}^2+ |\int (\chi-1)\tilde q_a^2\omega dy |
+|\int \tilde q_a \nabla \chi \Psi_{\tilde q_a}\omega dy|,
\end{align*}
Then, we get
\[
\|\psi_{\tilde q}\|_{L^2_\omega}^2 \leq \frac{1}{14 \alpha} \|\tilde q\|_{L^2_\omega}^2+ |\int (\chi-1)\tilde q_a^2\omega dy |
+|\int \tilde q_a \nabla \chi \Psi_{\tilde q_a}\omega dy|+\|\Psi_{\tilde q_{b}}\|_{L^2_\omega}^2,
\]
we use the fact that $\nabla \chi$ and $\chi-1$ are supported in $|y|\lesssim s^{-\alpha}$ and by the bootstrap bound we estimate the second and third term in the last inequality and we obtain 

\begin{equation} \label{estimation-II-part1}
\|\psi_{\tilde q}\|_{L^2_\omega}^2 \leq \frac{1}{14 \alpha} \|\tilde q\|_{L^2_\omega}^2+ A^8 e^{-\eta s^{2\alpha}},\mbox{ for some }\eta>0.
\end{equation}

Now, we focus on the estimation of $\|\tilde \varphi \nabla\tilde q\|_{L^2_\omega}$, 
\[
    \|\tilde \varphi \nabla\tilde q\|_{L^2_\omega}^2
 \leq\left|\int_{|y|\leq s^{-\zeta}}|\tilde \varphi \nabla\tilde q|^2 \omega dy+ \int_{|y|\geq s^{-\zeta}}|\tilde \varphi \nabla\tilde q|^2 \omega dy \right |
\]
Standard parabolic regularity and Sobolev and the bootstrap estimate \eqref{est:bootstrapL2ome}, gives $\|\nabla q\|_{L^\infty(|y|\leq s^{-\zeta})}\lesssim s^{-3}$, we then conclude by the pointwise estimate \eqref{est:pointwise_Psiqys}. We derive as in \eqref{rough-estimate-I},

\begin{equation}\label{estimation-II-part2}
    \|\tilde \varphi \nabla\tilde q\|_{L^2_\omega}^2
 \lesssim A^2s^{-6-2\zeta}+ A^6 e^{-\eta s^{2\zeta}}.
\end{equation}
and we conclude from \eqref{estimation-II-part1} and \eqref{estimation-II-part2},
\[|II|\lesssim s^{-\eta}\|\tilde q\|_{L^2_\omega}+ Cs^{-6}\mbox{, for some }\eta >0.\]
Let us now estimate $III$. Using Cauchy-Schwarz
 \begin{align*} 
|III |\lesssim  |\int \tilde\varphi\alpha\tilde q\,\Psi_{\tilde q}\cdot y\omega dy|
 &\leq  \|\Psi_{\tilde q}\|_{L^2_\omega}\||y|\tilde \varphi \tilde q\|_{L^2_\omega}.
\end{align*}
Arguing as in \eqref{rough-estimate-I}, we get
\[ \||y|\tilde \varphi \tilde q\|_{L^2_\omega}^2\lesssim s^{-\zeta} \|\tilde q\|^2_{L^2_{\omega}}+A^6e^{-\eta s^{2\zeta}}\mbox{, for some }\eta>0,\]
proceeding in the same way as for the integral II, we obtain the estimation on the third integral $III$ and we conclude that
\begin{align} \langle  \tilde V \tilde q,\tilde q \rangle_\omega &=-\frac{3}{2} \|\tilde q\|_\omega^2+ I+ II+III,\\
& \lesssim (-\frac{3}{2}+s^{-\zeta} )\|\tilde q\|_\omega^2 + A^8 e^{-\eta s^{2\zeta}},\mbox{ for some } \eta>0.
\end{align}
Splitting the integral, then integrating by parts, and applying the Cauchy-Schwarz inequality, together with the estimates \eqref{est:roundbound_qys} and \eqref{estimation-II-part1}, we obtain

\begin{align*}
|\langle\nabla \cdot (\tilde q \Psi_{\tilde q}), \tilde q\rangle_\omega|&\lesssim  \left |\int \tilde q^3 \omega dy+ \int \nabla \tilde q\cdot \Psi_{\tilde q} \tilde q\omega dy\right |,\\
&\lesssim |\int \tilde q^3 \omega dy|+ |\int y\cdot \Psi_q \tilde q^2 \omega dy |, \\
&\lesssim |\int \tilde q^3 \omega dy|+ \|\Psi_{\tilde q}\|_{L^2_\omega}\||y| \tilde q^2 \|_{L^2_\omega},\\
&\lesssim s^{-\zeta}\|\tilde q\|_{L^2_\omega}+ A^8 e^{-\eta s^{2\zeta}}\mbox{, for some }\eta >0. 
\end{align*}
For the error term, we use the orthogonality and Cauchy-Schwarz, together with \eqref{est:EhatinL2ome}, to estimate the nonlinear term as
\begin{align*}
  |  \langle \tilde E,\tilde q \rangle_\omega|&=| \langle \hat R, \tilde q\rangle_\omega|\\
  &\leq \frac 14 \|\tilde q\|^2_{L^2_\omega}+ C \|\hat R\|^2_{L^2_\omega}\leq \frac 14 \|\tilde q\|^2_{L^2_\omega}+ C s^{-6}.
\end{align*}
Combining the above estimates and choosing $s_0=s_0(A) \gg 1$, we obtain the desired estimate and complete the proof of Lemma \ref{Lemma-energy-estimate}.
\end{proof}

\subsection{Energy estimate in the  intermediate region}
We perform an energy estimate to control the solution in the intermediate region $1 \lesssim |y| \lesssim s^{\alpha}$. We claim the following

\begin{lemma}[Energy estimate in the intermediate region]\label{Lem-energy-estimate} Let $A\geq 1$ and $s\geq s_0=s_0(A) \gg 1$ and $q(s) \in \Sc_A(s)$. We have

\begin{equation}\label{energy-estimation-q-flat}
\frac{d}{ds}\|q(s)\|_\flat^2 \leq -\delta \|q(s)\|_\flat^2+ C_K s^{-3-\alpha}
\end{equation}
\begin{equation}\label{energy-estimation-q-flat-1}
\frac{d}{ds}\|(|y| \nabla q(s)\|_\flat^2 \leq  -\delta \|(|y| \nabla q(s)\|_\flat^2+ C_K  \left (\|q\|^2_\flat+s^{-3-\alpha}\right )
\end{equation}
\begin{equation}\label{energy-estimation-q-flat-2}
\frac{d}{ds}\||y|^2 \nabla^2q(s)\|_\flat^2 \leq  -\delta \||y|^2 \nabla^2q(s)\|_\flat^2+ C_K\left (\||y| \nabla q(s)\|_\flat^2+\|q(s)\|_\flat^2 +s^{-3-\alpha}\right )
\end{equation}
for some $\delta>0$.
\end{lemma}

\begin{proof}
To simplify the notation, let us write
\[\cK(y)=\chi(y),\;\; \int_{\Rb^3} \square dy=\int \square dy.\]

From the equation of $q$, given by \eqref{eq:qys}, we have

\begin{equation}
\frac{1}{2}\frac{d}{ds}\|q(s)\|_\flat^2 = \int_{\Rb^3} \big(1 - \cK \big) \left (    \Ls q - \frac {\mathbf{b}}{s} L q -\nabla \cdot(q \Psi_{q}) + \hat E \right )  \frac{q (y,s)}{|y|^{14}} \frac{dy}{|y|^2}, 
\end{equation}
From definition \eqref{def:Lsq} of $\Ls$, we have
\begin{align}
	\Ls q &= \Delta q - \frac 12 y \cdot \nabla q - q - \nabla \cdot (q s^\alpha\Psi_\Wc(\xi) + \Wc(\xi) \Psi_q),
\end{align}
and from \eqref{def:Lhat} $L$ is the small linear term 
\begin{equation}
	\begin{array}{ll}
		L q &= \Psi_{\Xi}.\nabla q -2\Xi q + \nabla \Xi . \Psi_{q},
	\end{array}
\end{equation}
and by \eqref{def:Ehat}, $\hat E$ is the generated error
\begin{equation}
	\hat E =-\pa_s \Wc(\xi) +  \Delta_y \Wc(\xi)  + \frac{\mathbf{b}}{s^2}\Xi 
	-\frac{\mathbf b}{s}\pa_s \Xi  +\frac {\mathbf{b}}{s} \Ls \Xi -\frac{\mathbf{b}^2}{s^2} \nabla_y.(\Xi \Psi_\Xi), 
\end{equation}
where $\Wc$ and $\Xi$ are introduced in \eqref{def:varphiys_Xi} and \eqref{def:Wcxi}.
\\
We recall \eqref{def:varphiys_Xi}: $\varphi (y,s)=\Wc (\xi)+\frac{b}{s}\Xi (y,s)$, then, we can rewrite the equation of $q$ as follows:
\[\begin{array}{lll}
\pa_s q &=&\left (\Lc +\frac{b}{s} L\right )q-\nabla\cdot(q\Psi_q)+\hat E,\\

&=&\Delta q-\left (\frac 12 y +\Psi_\varphi \right )\cdot \nabla q-(1-2\varphi )q-\nabla\varphi\cdot \Psi_ q-\nabla\cdot(q\Psi_q)+\hat E.
\end{array}
\]
Then, we obtain

\begin{equation}
\frac 12 \frac{d}{ds} \|q\|_\flat^2 =\int (1-\chi) \left ( \Delta q-\left (\frac 12 y +\Psi_\varphi \right )\cdot \nabla q-(1-2\varphi )q-\nabla\varphi\cdot \Psi_ q-\nabla\cdot(q\Psi_q)+\hat E \right )  \frac{q}{|y|^{16}} dy
\end{equation}

We compute by integration by parts and use the fact that the compact support of $\nabla \cK $ and $\Delta \cK$ is in $(K,2K)$, and using $-\nabla \cdot \Psi_q=q$, we have

\begin{align*}
I &=\int (1-\chi)\, q\,\Delta q\,|y|^{-16}\,dy\\
& =
\int
\Big(
24|y|^{-18}\, y\cdot \nabla \chi
-\frac12 |y|^{-16}\Delta \chi
+120(1-\chi)|y|^{-18}
\Big)\, q^2\,dy
-
\int
(1-\chi)\frac{|\nabla q|^2}{|y|^{16}}\,dy,\\
& \leq -\int
(1-\chi)\frac{|\nabla q|^2}{|y|^{16}}\,dy+ \frac{C}{K^{16}}\int_K^{2K} q^2 dy+ \frac{C}{K^2}\|q\|_\flat^2,\\
&\leq  -\|\nabla q\|_\flat^2+ \frac{C}{K^{16}}\int_K^{2K} q^2 dy+ \frac{C}{K^2}\|q\|_\flat^2.
\end{align*}
By the bootstrap bound and decomposition of $q=q_\Sigma +\tilde q$ given by \eqref{def:veptilde}, we get
\begin{align}\label{estimation-integral-cut-off}
    \int_K^{2K} q^2&\leq e^{\alpha K^2}\|q\|_{L^2_\omega}^2 \leq e^{\alpha K^2}
(\|q_\Sigma \|_{L^2_\omega}^2+\|\tilde q\|_{L^2_\omega}^2)\\
&\leq e^{\alpha K^2}\left (\frac{A^2}{s^6}+\frac{A^4 \ln^2 s}{s^4}\right )\leq s^{-3-\alpha}.
\end{align}
By integration by parts, we get

\begin{align*}
II &=-\int (1-\chi)
\left (\frac 12 y +s^\alpha \Psi_\Wc+\frac b s \Psi_\Xi\right )\cdot \nabla qq\,|y|^{-16}\,dy \\
& =-\frac12
\int
\nabla\chi\cdot
\left(
\frac12 y
+s^\alpha \Psi_{\mathcal W}
+\frac{b}{s}\Psi_{\Xi}
\right)
|y|^{-16}
\,q^2\,dy \\
& \quad
+
\frac12
\int
(1-\chi)
|y|^{-16}
\nabla \cdot
\left(
\frac12 y
+s^\alpha \Psi_{\mathcal W}
+\frac{b}{s}\Psi_{\Xi}
\right)
q^2\,dy\\
& \quad 
-8
\int
(1-\chi)
|y|^{-18}
\left(
\frac12 y
+s^\alpha \Psi_{\mathcal W}
+\frac{b}{s}\Psi_{\Xi}
\right)\cdot y
\,q^2\,dy ,\\
&= -\frac12
\int
\nabla \chi\cdot
\left(
\frac12 y
+s^\alpha \Psi_{\mathcal W}
+\frac{b}{s}\Psi_{\Xi}
\right)
\frac{q^2}{|y|^{16}}
\,dy-\frac{13}{4} \|q\|_\flat^2,\\
& \quad -\int (1-\chi)
\left( -\frac 12 s^\alpha \nabla \cdot \Psi_{\mathcal W}
-\frac 12\frac{b}{s}\nabla \cdot  \Psi_{\Xi}   +8 \left (s^\alpha \frac{\Psi_{\mathcal W}\cdot y}{|y|^2}
+\frac{b}{s}\frac{\Psi_{\Xi}\cdot y}{|y|^2} \right )\right )\frac{q^2}{|y|^{16}}
\,dy,
\end{align*}
and 
$$
III=\displaystyle -\int (1-\chi)(1-2\varphi )\frac{q^2}{|y|^{16}} dy. 
$$
Summing the second and third integrals, we obtain
\begin{equation}\label{estimation-II+III}
\begin{array}{ll}
II+III=&\\
=\displaystyle -\frac12
\int
\nabla \chi\cdot
\left(
\frac12 y
+s^\alpha \Psi_{\mathcal W}
+\frac{b}{s}\Psi_{\Xi}
\right)
\frac{q^2}{|y|^{16}}
\,dy-\frac{17}{4} \|q\|_\flat^2,&\\
\underbrace{-\displaystyle\int (1-\chi)\left [\left( -\frac 12 s^\alpha \nabla \cdot \Psi_{\mathcal W}+8s^\alpha \frac{\Psi_{\mathcal W}\cdot y}{|y|^2}-2 \Wc \right )
+\frac{b}{s}\left (-\frac 12\nabla \cdot  \Psi_{\Xi}   +8 \frac{\Psi_{\Xi}\cdot y}{|y|^2}-2 \Xi \right )\right ]\frac{q^2}{|y|^{16}} dy}_{J_1}&
\end{array}
\end{equation}
The term with the cutoff $\nabla \chi$ is estimated as in \eqref{estimation-integral-cut-off},
\[\big |\displaystyle -\frac12
\int
\nabla \chi\cdot
\left(
\frac12 y
+s^\alpha \Psi_{\mathcal W}
+\frac{b}{s}\Psi_{\Xi}
\right)
\frac{q^2}{|y|^{16}}
\,dy\big | \lesssim K^{-16} \int_K^{2K} q^2dy \lesssim s^{-3-\alpha}. \]
\medskip
\noindent For the last linear term
\[
\begin{array}{l}
IV=\displaystyle -\int \frac{ (1-\chi)}{|y|^{16}}\nabla\varphi\cdot \Psi_ qqdy,
\end{array}
\]
we use integration by parts
\begin{equation}\label{estimation-IV}
\begin{aligned}
IV
&=  \int\varphi \,\frac{q}{|y|^{16}}\, \nabla \chi \cdot \Psi_q \, dy \quad - 16 \int \varphi \, q(1-\chi)\, \frac{y \cdot \Psi_q}{|y|^{18}}  dy \\
&\quad + \int \varphi \,(1-\chi)\, \frac{\nabla q \cdot \Psi_q}{|y|^{16}} \, dy \quad \underbrace{- \int \varphi \,(1-\chi)\, \frac{q^2}{|y|^{16}} dy}_{J_2}.
\end{aligned}
\end{equation}
Following  the estimation \eqref{estimation-integral-cut-off}, we get 
\[\left |\int\varphi \,\frac{q}{|y|^{16}}\, \nabla \chi \cdot \Psi_q  dy\right |\lesssim s^{-3-\alpha}. \]
For the second and third integrals, we use the Cauchy-Schwarz inequality,  Young’s inequality, and the pointwise estimate \eqref{est:pointwise_Psiqys}
\[\left | \int \varphi \, q(1-\chi)\, \frac{y \cdot \Psi_q}{|y|^{18}} \, dy|\right | \leq A^4K^{-\sigma} Ks^{-\alpha} C\left (\|q\|_\flat^2 +\|\varphi\|_\flat^2 \right )\leq \frac{CA^4 K^{-\sigma}}{s^\alpha}\|q\|_\flat^2+C s^{-3-\alpha}, \]

\[\left |\int \varphi \,(1-\chi)\, \frac{\nabla q \cdot \Psi_q}{|y|^{16}}  dy\right |\leq A^4K^{-\sigma} Ks^{-\alpha} C\left (\|\nabla q\|_\flat^2 +\|\varphi\|_\flat^2 \right )\leq \frac{CA^4 K^{-\sigma}}{s^\alpha}\|\nabla q\|_\flat^2+C s^{-3-\alpha}. \]
Using $\|\frac{b}{s}\Xi\|_\infty=\mathcal O (s^{-\alpha})$, \eqref{def:Wcxi}, \eqref{def:PsiWcxi}, $s^\alpha \Psi_\Wc=-y Q(Z) $ and the monotonicity of $Q$, $\varphi(y,s)=3Q(Z)+6ZQ'(Z)+\frac{b}{s}\Xi$, we estimate $J_1 + J_2$, where $J_1$ and $J_2$ are integral terms labeled in \eqref{estimation-II+III} and \eqref{estimation-IV}. We have
from \eqref{def:Wcxi}, \eqref{def:PsiWcxi}, the fact that $s^\alpha \Psi_\Wc=-y Q(Z) $ and the monotonicity of $Q$, 
\[-\left (-\frac 12s^\alpha \nabla \cdot \Psi_{\mathcal W}+8s^\alpha \frac{\Psi_{\mathcal W}\cdot y}{|y|^2}-2 \Wc\right )=\frac 1 2\Wc+8 Q(Z)=\frac{19}{2} Q(Z)+9 ZQ'(Z)\leq \frac{19}{6},\]
\[ \| -\frac 12\nabla \cdot  \Psi_{\Xi}   +8 \frac{\Psi_{\Xi}\cdot y}{|y|^2}-2 \Xi\|_\infty=\|\frac 12\Xi+8 \chi (\xi)\frac{\tilde G_6(y)\cdot y}{|y|^2} \|_\infty=\mathcal O (s^{-\alpha}).  \]
Hence, taking $K \gg 1$, the full linear term is estimated by
\begin{equation}\label{estimation-linear-part-q-interm}
    \begin{array}{ll}
      \displaystyle\int (1-\cK) \frac{q \left (\Lc +\frac bs L\right )q}{|y|^{16}} dy &\leq \left ( \frac{19}{6}-\frac{17}{4}+\frac{CA^4}{K^\sigma s^{\alpha}}+\frac{C}{K^2}\right )\|q(s)\|_\flat^2\\
& + \left (-1+\frac{CA^4}{K^\sigma s^\alpha}\right )\|\nabla q(s)\|_\flat^2+ C s^{-3-\alpha},\\
&\leq -\frac{13}{12} |q(s)\|_\flat^2+ C s^{-3-\alpha}.
    \end{array}
\end{equation}
For the nonlinear term, after integration by parts, we get
\begin{align*}
|V|=
&=\left |\int  (1-\chi)\nabla\cdot(q\Psi_q)\frac{q}{|y|^{16}} \, dy.\right |\\
&=\left |-\frac12 \int q^2 \frac{\nabla \chi}{|y|^{16}} \cdot \Psi_q \, dy
-8 \int q^2 (1-\chi)\frac{y}{|y|^{18}} \cdot \Psi_q \, dy +\frac12 \int \frac{(1-\chi)}{|y|^{16}} q^3  dy\right |\\
&\lesssim \left (\|\Psi_q(s)\|_\infty + \|q(s)\|_\infty\right )\|q(s)\|_\flat\lesssim A^4 s^{-\alpha} \|q(s)\|_\flat.
\end{align*}
For the error term, we use the Cauchy-Schwarz inequality and Young's inequality to get
\[
|VI|= \left | \int (1-\chi)\frac{|q||\hat E|}{|y|^{16}}\right |\leq \frac{1}{4}\|q(s)\|_\flat^2 +C\|\hat E|\|_\flat^2
\leq  \frac{1}{4}\|q(s)\|_\flat^2 +C s^{-3-\alpha}.\]
Collecting all the estimates and taking $s_0(A, K) \gg 1$ so that $\frac{CA^4}{K^\sigma s^\alpha} \leq \frac{1}{12}$, we obtain
\begin{align*}
    \frac{1}{2}\frac{d}{ds}\|q(s)\|_\flat^2 &\leq \left (\frac 14 -\frac{13}{12}+\frac{CA^4}{K^\sigma s^{\alpha}}\right )\|q(s)\|_\flat^2+ \frac{C}{s^{3+\alpha}} \leq -\frac{3}{4} \|q(s)\|_\flat^2 +  \frac{C}{s^{3+\alpha}},
\end{align*}
which concludes the proof of \eqref{energy-estimation-q-flat}.\\

For the estimates \eqref{energy-estimation-q-flat-1} and
\eqref{energy-estimation-q-flat-2}, we use the same weighted energy argument. For $k,i,j\in\{1,2,3\}$, we set
\[
f_{1,k}=|y|\partial_k q,\qquad f_{2,ij}= |y|^2 \partial_{ij}q.
\]
Writing $\mathcal A=\Ls-\frac{\mathbf b}{s}L$ and $\mathcal N=-\nabla\cdot(q\Psi_q)+\hat E$, equation
\eqref{eq:qys} yields
\[
\partial_s f_{1,k}
=\mathcal A f_{1,k}
+[|y|\partial_k,\mathcal A]q+|y|\partial_k\mathcal N,
\]
and
\[
\partial_s f_{2,ij}
=\mathcal A f_{2,ij}
+[|y|^2\partial_{ij},\mathcal A]q+|y|^2 \partial_{ij}\mathcal N.
\]
The principal linear contributions are treated by integration by parts as in the derivation of \eqref{estimation-linear-part-q-interm}. The commutators with the diffusion and transport operators produce lower-order weighted derivatives and terms that can be treated by Cauchy--Schwarz and Young's inequalities, together with the dissipative gradient term. The differentiated nonlinear terms and $\hat E$ are to be estimated in the same weighted spaces using the pointwise bounds on $q$ and $\Psi_q$ and the corresponding derivative bounds on the error. Summing over the indices gives the form of
\eqref{energy-estimation-q-flat-1}--\eqref{energy-estimation-q-flat-2}. This concludes the proof of Lemma \ref{Lem-energy-estimate}. 
\end{proof}

\subsection{Estimate for the outer region} \label{sec:outer}

This section is to derive estimates of $\vep$ in the outer region $y \gg s^{\alpha} (\xi \gg 1)$. The basic fact is that the leading part behaves like the Hermite operator $\Hs = \Delta - \frac 1{2}y\cdot \nabla - \textup{Id}$, from which we can employ the following semigroup generated by $\Hs$ to perform an $L^\infty$-estimate directly from Duhamel's formulation. 

\begin{lemma}[Properties of the semigroup $e^{s \Hs}$] \label{lemm:semigroupH} The kernel of the semigroup $e^{s \Hs}$ is given by 
\begin{equation}\label{def:kernelLalp}
e^{s\Hs}(y,z)  = \frac{e^{-s}}{[4\pi(1 - e^{-s})]^\frac{3}{2}} \exp\Big(  - \frac{1}{4} \frac{ |z - y e^{-s/2}|^2}{(1 - e^{-s})} \Big). 
\end{equation}
The action of $e^{s \Hs}$ on the function $g: \Rb^{3} \to \Rb$ is defined by 
$$e^{s \Hs} g(y) = \int_{\Rb^{d}} e^{s\Hs} (y,z) g(z) dz.  $$
(i) For all bounded functions $g$ and bounded vector fields $G$, we have \\
$$\big\| e^{s \Hs} g\big\|_\infty \leq e^{-s}\|g\|_\infty, \qquad \big\| e^{s \Hs}\nabla \cdot G \big\|_\infty \leq \frac{C e^{-s}}{\sqrt{1 - e^{-s}}} \|G\|_\infty.$$
(ii) For $R, a > 0$ with $a/R < 1$ and $m \geq 0$, let $\|g\|_{m,R,a} = \sup_{y}(R + a|y|)^m |g(y)|$, one has 
$$\|e^{s\Hs}g\|_{m,R,a}\leq C_{m} e^{-(1 - m/2)s}\|g\|_{m,R,a}, \quad \|e^{s\Hs}\nabla \cdot G\|_{m,R,a}\leq C_{m} \frac{e^{-(1 - m/2)s}}{\sqrt{1 - e^{-s}}}\|G\|_{m,R,a}.$$
\end{lemma}
\begin{proof} The formulation \eqref{def:kernelLalp} can be verified by a direct check after a change of variable, thanks to the fact that the function $\rho_0(z) = e^{-\frac{|z|^2}{4}}$ satisfies $\Delta \rho_0 + \frac{1}2 z \cdot \nabla \rho_0 + \frac{3}2\rho_0 = 0$ for all $z \in \Rb^{3}$. The estimates in (i) are straightforward from \eqref{def:kernelLalp}. For the decay-weighted estimates (ii), we write $z = e^{-s/2}y + h$ in the kernel and use $\frac{R + a|y|}{R + a|z|} \leq e^{s/2}(1 + a\frac{|h|}{R}) \leq e^{s/2}(R + |h|)$ to get the conclusion.
\end{proof}

\begin{lemma}[Weighted outer estimate]\label{lemm:outer}
For $\eta\in(0,1/2)$, $K\gg 1$, $\tau \gg 1$ and $S > 0$ fixed constants, suppose that
$\varepsilon(s)\in\Sc_A(s)$ for $s\in[\tau,\tau + S]$, we define
\[
 \|\varepsilon(s)\|_{\out}=\sup_{|\xi|\geq K}|\xi|^{2-\eta}|\varepsilon(\xi,s)|.
\]
Then for $s \in [\tau, \tau + S]$, we have
\begin{equation}\label{est:vepoutDuh}
\|\varepsilon(s)\|_{\out}\leq C_\eta e^{-\frac{\eta}{2}(s-\tau)}\|\varepsilon(\tau)\|_{\out}
 + \frac{1}{4} \left(\frac{A^4}{\tau^{2\alpha}} + \frac{A^8}{\tau^{4\alpha}} \right) (1 + s - \tau).
\end{equation}
\end{lemma}
\begin{proof} We write $g(y,s)=\varepsilon(s^{-\alpha}y,s)$ and
$g^{\out}(y,s)=(1-\chi_K(s^{-\alpha}y))g(y,s)$. From \eqref{eq:eps_ex}, the equation for $g^{\out}$ reads as
\begin{equation}\label{eq:vep1}
	\pa_s g^\out =  \Hs g^\out-\nabla\cdot \left (  \vep^\out \Psi_{\Wc}+\Wc \Psi_{\vep^\out} \right ) -\nabla \cdot \left ( \big(1 - \chi_{_K}(\xi)\big) \vep\Psi_{\vep} \right )+ \tilde F^{\out}(\xi,s, \vep) + \Theta^{\out}(\xi,s, \vep),
\end{equation}
where $\Hs = \Delta - \frac{1}{2}y\cdot \nabla - \textup{Id}$, and
\[\begin{array}{ll}
\tilde	F^{\out}(\xi, s, \vep) &= \big (1 - \cK(\xi)\big) E(\xi, s)=   \big (1 - \cK(\xi)\big )\left ( \frac{1}{s^{2\alpha}} \Delta \Wc(\xi) + \frac{\alpha}{s} \xi. \nabla \Wc\right ), \\
\Theta^{\out}(\xi,s, \vep) &= \frac{1}{s^{2\alpha}} \big ( \vep \Delta \cK + 2\nabla \cK .\nabla \vep \big ) + \Big ( \frac{\alpha}{s}\xi - \frac{\xi}{2} - \Psi_{\Wc} -\Psi_{\vep} \Big ).\nabla \cK \vep .
\end{array}\]
We set 
$$\mathcal M(s)=\sup_y (K+s^{-\alpha}|y|)^{2 - \eta}|g^{\out}(y,s)|,$$
then, using Duhamel's formula, the weighted
semigroup estimate (ii) in Lemma~\ref{lemm:semigroupH} with $R = K, a = s^{-\alpha}, m = 2 - \eta$, yield the following bound for $\Mc(s)$,
\begin{align}\label{eq:weighted-outer-duhamel}
\mathcal M(s)&\leq C_{\eta}e^{-\frac\eta 2(s-\tau)}\mathcal M(\tau)\\
&\quad+C_{\eta}\int_\tau^s e^{-\frac\eta 2(s-\sigma)}
\left(\mathcal F_0(\sigma) +\frac {\mathcal F_1(\sigma)}{\sqrt{1-e^{-(s-\sigma)}}}\right)
\,d\sigma,\nonumber
\end{align}
where $\mathcal F_0$ and $\mathcal F_1(\sigma)$ denotes the corresponding weighted norms of all divergence and nondifferentiated source terms. We estimate the source terms using
$|\Wc(\xi)|\lesssim\langle\xi\rangle^{-2}$,
$|\Psi_{\Wc}(\xi)|\lesssim\langle\xi\rangle^{-1}$,
$|\Delta\Wc(\xi)|\lesssim\langle\xi\rangle^{-4}$ and
$|\xi\cdot\nabla\Wc(\xi)|\lesssim\langle\xi\rangle^{-2}$.
The bootstrap bound \eqref{est:roundbound_qys} gives $|\varepsilon(\xi, s)|\leq A^4s^{-2\alpha}|\xi|^{-(2 -\eta)}$
on $|\xi|\geq K$, while \eqref{est:pointwise_Psiqys}
and \eqref{def:vxiswys} give
$|\Psi_\varepsilon(\xi,s)|\lesssim A^4s^{-2\alpha}
\langle\xi\rangle^{-\sigma}$ for any $0<\sigma<1-\eta$.
Consequently, on the support of $1-\chi_K$, we have
\begin{align*}
 |\xi|^{2 - \eta}|\varepsilon\Psi_{\Wc}|
 &\lesssim A^4s^{-2\alpha}K^{-1},\\
 |\xi|^{2 - \eta}|\Wc\Psi_\varepsilon|
 &\lesssim A^4s^{-2\alpha}K^{-\eta-\sigma},\\
 |\xi|^{2 - \eta}|\varepsilon\Psi_\varepsilon|
 &\lesssim A^8s^{-4\alpha}K^{-\sigma},\\
 |\xi|^{2 - \eta}|(1-\chi_K)E|
 &\lesssim K^{-\eta}(s^{-2\alpha}+s^{-1}) \lesssim K^{-\eta} s^{-2\alpha}.
\end{align*}
The commutators from the cutoff are supported in
$K\leq|\xi|\leq2K$. Applying the intermediate-region bounds
\eqref{est:bootstrap_int} and the pointwise estimates in
Lemma~\ref{lemm:propSA} bounds their weighted norm by
$C_K(A^3s^{-2\alpha}+A^2s^{-(3+\alpha)/2})$, where the $A^3$ factor follows from the intermediate-region, 
bootstrap bound \eqref{est:bootstrap_int}. Since $K, \eta$ are fixed parameters before choosing $A$, we can ensure $C_\eta C_K(A^3s^{-2\alpha}+A^2s^{-(3+\alpha)/2})\leq K^{-1}A^{4} s^{-2\alpha}$ by taking $A$ sufficiently large. Combining these estimates in \eqref{eq:weighted-outer-duhamel} yields 
\begin{align*}
\Mc(s)&\leq C_{\eta}e^{-\frac{\eta}{2}(s-\tau)}\Mc(\tau)\\
 &\qquad + C_\eta K^{-\min\{1,\sigma, \eta\}} \int_\tau^s e^{-\frac{\eta}{2}(s-\sigma)}\left(1+\frac1{\sqrt{1-e^{-(s-\sigma)}}}\right)
 \left(A^4\sigma^{-2\alpha} +A^8\sigma^{-4\alpha}\right)d\sigma.
 \end{align*}
Using integrability of $(1-e^{-\theta})^{-1/2}$ at $\theta=0$ and taking $K$ large enough, we end up with 
$$\Mc(s)\leq C_\eta e^{-\frac{\eta}{2}(s-\tau)}\Mc(\tau) + \frac{1}{8} \left(\frac{A^4}{\tau^{2\alpha}} + \frac{A^8}{\tau^{4\alpha}}\right)(1 + s - \tau).$$
The weight $|\xi|^{2 -\eta}$ is bounded by $(K+|\xi|)^{2 - \eta}$, so $\|\varepsilon(s)\|_\out \leq \Mc(s)$. Since $g^{\out}=g$ on $|\xi|\geq 2K$; the transition annulus $K \leq |\xi| \leq 2\xi$ is controlled directly by the intermediate estimates of size $C_K(A^3\tau^{-2\alpha}+A^2\tau^{-(3+\alpha)/2}) \leq \frac{1}{4}A^{4}\tau^{-2\alpha}$, from which we obtain the desired estimate and conlude the proof of Lemma \ref{lemm:outer}.
\end{proof}

\subsection{Existence of solutions in the bootstrap regime}
The main idea is that if we start with initial data $q(s_0)\in \Sc_A(s_0)$, then the corresponding solution $q(s)$ to equation \eqref{eq:qys} is trapped in the shrinking set $\Sc_A(s)$ for all $s\geq s_0$. In particular, we consider the initial data which is invariant under independent coordinate reflections and coordinate permutations \eqref{eq:invariance}. Let
$$ \mathcal J_+=\{(i,j,k):i+j+k\in\{0,2,4\}\}/\text{permutations},
 \qquad \dim\mathcal J_+=4. $$ 
and take initial data of the form
\begin{equation}\label{initial-data}
    q(y,s_0)=\Wc(\xi)+\hat q(y,s_0),
 \end{equation}
where
 \begin{align}
     \hat q(y,s_0)=\hat \Xi_{A, s_0}[\mathbf d](y)&=\frac{A}{s_0^2}\left[\sum_{(i,j,k) \in \mathcal{J}_+}  d_{ijk}\nabla .\big(\tilde G_{ijk}(y)\chi(\xi)\big)\right] \chi_0(\xi) \nonumber\\
     & + \left[\frac{A^{3/2} d_{42}}{s_0^2} \nabla .\big(\tilde G_{42}(y)\chi(\xi)\big) + \frac{A^{5/4} d_{222}}{s_0^2} \nabla .\big(\tilde G_{222}(y)\chi(\xi)\big) \right]\chi_0(\xi),
 \end{align}
and $\tilde G_{ijk}$ is defined in \eqref{def:Gijk} and 
$$\tilde G_{42} = \tilde G_{420} + \tilde G_{240} + \tilde G_{042} + \tilde G_{022} + \tilde G_{204} + \tilde G_{402}.$$
We note that for $\mathbf{d} = (d_0, d_2, d_{22}, d_4, d_{42}, d_{222}) \in B_1(\mathbb{R}^6)$ (the unit ball in $\Rb^6)$ with $d_0 = d_{000}, d_{2} = d_{200} = d_{020} = d_{002}$, $d_{22} = d_{220} = d_{202} = d_{022}$, $d_{4} = d_{400} = d_{040} = d_{004}$, the initial data $q(s_0)$ belongs to $\Sc_A(s_0)$ with strict inequalities, except for the components $q_\nu, \nu \in \mathcal J_+$, $q_{42}$ and $q_{222}$. We claim the following. 
 \begin{proposition}[Bootstrap improvement and finite-dimensional reduction] \label{prop:bootstrapimproved} Let $K\gg1$, $A=A(K)\gg1$, $s_0=s_0(A,K)\gg 1$, and $q(s)$ is the solution to \eqref{eq:qys} with initial data \eqref{initial-data}. Then every finite first exit time $s_*$ of $q(s)$ from the bootstrap regime $\Sc_A(s)$ must occur through at least one finite-dimensional coordinate $q_\nu$ with $\nu\in\mathcal J_+$, or through one of the neutral coordinates $q_{42}$ and  $q_{222}$. Moreover, the corresponding normalized coordinates
\begin{equation*}
    \nu \in \mathcal J_+,\;\; Q_\nu(s) = \frac{s^2 q_\nu(s)}{A}, \quad Q_{42}(s) = \frac{s^2 q_{42}(s)}{A^{3/2}}, \quad Q_{222}(s) = \frac{s^2 q_{222}(s)}{A^{5/4}}
\end{equation*}
satisfy 
\begin{equation}
     \nu \in \mathcal J_+,\;\; Q_\nu'(s_*) Q_{\nu}(s_*) > 0, \quad Q_{42}'(s_*) Q_{42}(s_*) > 0, \quad Q_{222}'(s_*) Q_{222}(s_*) > 0,
\end{equation}
at the boundary, namely $|Q_\nu| = 1$, $|Q_{42}| = 1$ and $|Q_{222}| = 1$. 
\end{proposition}
\begin{proof} We first consider a nonzero-eigenvalue coefficient of degree $m\in\{8,10\}$. By Lemma~\ref{lem:finitepart}, its equation has the form
\[
 q_{ijk}'=(1-m/6)q_{ijk}+\Oc(s^{-2}), \quad i+j+k = m \in \{8,10\}.
\]
At the boundary $|q_{ijk}(s)|=As^{-2}$, the leading eigenvalue $1-m/6<0$ dominates the boundary derivative $-2As^{-3}$, provided $A$ is chosen larger than the constants independent of $A$ in the $s^{-2}$ source. Thus these coefficients cannot reach their boundary.

For the neutral mode $q_6$, its equation is 
$$q_6'(s) + \frac{2}{s}q_6(s) = \Oc(A^{5/4} s^{-3}),$$
where we used the bootstrap bounds $|q_{42}(s)| \leq A^{3/2}s^{-2}$ and $|q_{222}(s)| \leq A^{5/4}s^{-2}$. Changing the variable with $\tau  = \log s$ and $g_6(\tau) = q_6(s)$, we obtain
$$g_6'(\tau) = -2 g_6(\tau) + \Oc(A^{5/4} e^{-2\tau}).$$
Integrating in time yields
$$|g_6(\tau)| \leq e^{-2\tau} \big(e^{-2\tau_0} g_6(\tau_0) + CA^{3/2}(\tau - \tau_0)\big),$$
then, returning to $s$, we obtain 
$$|q_6(s)| \leq \frac{1}{s^2} \Big( s_0^2 |q_6(s_0)| + CA^{3/2} \log(s/s_0)\Big) \leq \frac{A^2}{2} \frac{\log s}{s^2} < \frac{A^2 \log s}{s^2},$$
where we used $s_0^2|q_6(s_0)| \leq \frac{A^2}{4}\log s_0$ from the projection of initial data on the eigenmode $H_6$.

Next, we let $\Ec(s)=\|\tilde q(s)\|_{L^2_\omega}^2$, then Lemma \ref{Lemma-energy-estimate} gives
\[
 \Ec'(s)\le-\delta \Ec(s)+Cs^{-6}.
\]
Variation of constants yields
\[
 \Ec(s)\le e^{-\delta(s-s_0)}\Ec(s_0)
 +C\int_{s_0}^s e^{-\delta(s-\tau)}\tau^{-6}\,d\tau.
\]
For $\Ec(s_0)$ strictly smaller than $As_0^{-6}$, this gives a
strict improvement of $\|\tilde q(s)\|_{L^2_\omega} <  As^{-3}$
for large $A,s_0$. 

For $j=0,1,2$, we set $\Ec_j(s)=\||y|^j\nabla^jq(s)\|_\flat^2$. Then, the intermediate-estimate from Lemma \ref{Lem-energy-estimate} provides
\[
 \Ec_0'\le-\delta \Ec_0+Cs^{-3-\alpha},\quad
 \Ec_1'\le-\delta \Ec_1+C(\Ec_0+s^{-3-\alpha}),\quad
 \Ec_2'\le-\delta \Ec_2+C(\Ec_1+\Ec_0+s^{-3-\alpha}).
\]
Induction and variation of constants give the strict improvement
of
$\Ec_j^{1/2}  <  A^{1+j}s^{-(3+\alpha)/2}$ for $A\gg 1$.

For the outer bound, Lemma~\ref{lemm:outer} now propagates the
weighted quantity
\[
 \Mc(s)=\sup_{|\xi|\ge K}|\xi|^{2-\eta}|\vep(\xi,s)|,
\]
with a damping exponent $\eta/2$. On the interval $s \in [\tau, \tau + \log A]$ for $\tau \geq s_0 \geq \log A \gg 1$, we have $\frac{1}{2\tau} \leq \frac{1}{s} \leq \frac{1}{\tau} \leq \frac{2}{s}$, thus, $\frac{1}{4}(A^4 \tau^{-2\alpha} + A^8 \tau^{-4\alpha})(1 + s - \tau) \leq \frac{1}{2}A^4 s^{-2\alpha}$ for $A \gg 1$, which gives a strict improvement $\|\varepsilon(s)\|_{\ex} < A^4 s^{-2\alpha}$. 

Finally, for $m=0,2,4$ the growing-mode equation from Lemma~\ref{lem:finitepart} reads as
\[
 q_\nu'-(1-m/6)q_\nu =   \Oc(s^{-2}), \quad \nu \in \mathcal J_+.
\]
At $|q_\nu(s)|=As^{-2}$, the renormalized quantity $Q_\nu(s) = \frac{s^2 q_\nu(s)}{A}$ satisfies 
\begin{equation}
    |Q_\nu(s)| = 1, \quad Q_\nu'(s) Q_\nu(s) \geq 1 - \frac{m}{6} + \frac{2}{s} - \frac{C}{A}  \geq \frac{1}{3} + \frac{2}{s} - \frac{C}{A} > 0,
\end{equation}
for $A, s_0 \gg 1$. Similarly, for the neutral modes $q_{42}$ and $q_{222}$, we have from Lemma~\ref{lem:finitepart} the renormalized quantities $Q_{42} = \frac{s^2 q_{42}}{A^{3/2}}$ and $Q_{222} = \frac{s^2 q_{222}}{A^{5/4}}$ satisfy at the boundary $|Q_{42}(s)| = |Q_{222}(s)|=1$, 
$$Q_{42}(s) Q_{42}'(s) \geq \frac{1}{s}\Big(\frac{149}{95} - \frac{1}{570 A^{1/4}} - \frac{C}{A^{1/2}} \Big) > 0, \quad Q_{222}(s)Q_{222}'(s) \geq \frac{1}{s}\Big( \frac{187}{95} - \frac{C}{A^{1/4}} \Big) > 0,$$
for $A \gg 1$. This concludes the proof of Proposition \ref{prop:bootstrapimproved}.   
\end{proof}

\begin{proposition}[Topological trapping] \label{prop:trappedsol} There are $s_0 \gg 1$, $A \gg 1$ and $\mathbf{d}$ with $|\mathbf d| \leq 1$, such that the solution $q(s)$ to \eqref{eq:qys} with the initial data \eqref{initial-data} is trapped in $\Sc_A(s)$ for all $s \geq s_0$.    
\end{proposition}
\begin{proof} From the local Cauchy problem of \eqref{eq:Smo}, for each initial datum $q(y,s_0)$ of the form \eqref{initial-data}, there is a unique solution $q(s) \in \Sc_A(s)$ for $s \in [s_0, s_*)$. If $s_* = +\infty$, we are done. If $s_* < +\infty$, we see from \eqref{prop:bootstrapimproved} that $q(s_*)$ touches the boundary of $\Sc_A(s_*)$ only for the components $q_\nu, \nu \in \mathcal J_+$, $q_{42}$ and $q_{222}$.  We then define the map 
$$\Theta: D(\Theta) \subset B_1 \to \partial B_1$$
by 
$$ \Theta(\mathbf d) = \left( \frac{s_*^2}{A} q_\nu(s_*), \frac{s_*^2}{A^{3/2}} q_{42}(s_*), \frac{s_*^2}{A^{5/4}}q_{222}(s_*)\right)_{\nu \in \mathcal J_+}.$$
If every solution exited at a finite time $s_*(\mathbf d)$,
transverse crossing property of Proposition \ref{prop:bootstrapimproved} and continuous dependence make $\Theta(\mathbf d)$ a continuous map of the closed finite-dimensional cube into its boundary. Its restriction to the boundary is the identity. Since those initial parameters already lie on an outgoing face, this is a retraction of the cube onto its boundary, contradicting Brouwer's fixed point theorem. Hence, there must be at least one set of parameters $\mathbf d$ for which $s_*(\mathbf d) = +\infty$.     
\end{proof}
\begin{proof}[Proof of Theorem \ref{Theorem-main-result}] From Proposition \ref{prop:trappedsol}, there exists a trapped solution $q(s)$ in $\Sc_A(s)$ for all $s \geq s_0$. The decomposition and the bootstrap estimates
\eqref{est:bootstrap_qijk}--\eqref{est:bootstrap_out} yield the inner and intermediate asymptotics in assertions (i)--(ii), using the approximate profile and the relation $s=|\log(T-t)|$.
The absence of blowup away from the origin follows from the outer control together with the local Cauchy theory of the appendix. For the final profile (iii), following the rescaling argument of \cite{NNZapde25}, we introduce the auxiliary function 
\begin{equation}\label{def:auxfunc}
    g(x_0,\xi,\tau)=(T-t_0)u(x,t),\;\; x=x_0+\xi \sqrt{T-t_0},\;\; t=t_0+\tau (T-t_0),
\end{equation}
where $t_0(x)$ is uniquely determined by

$$\left |X_0\right |=\sum_{i=1}^{3}x_{0,i}^6 =K_0 (T-t_0)^3|\log (T-t_0)|, \;\; K_0>>1.$$
Then, we can write 
\[
\log (T-t_0)\sim \frac 13\log |X_0|,\;\; T-t_0 \sim \frac{|X_0|^{\frac 13}}{K_0^{\frac 13} (\frac{1}{3}\log |X_0|)^{\frac 13}}= \frac{3^{\frac 13}|X_0|^{\frac 13}}{K_0^{\frac 13} (\log |X_0|)^{\frac 13}}.\]
From (i) of Theorem \ref{Theorem-main-result}, we obtain
  \[u^*(x_0)=\lim_{t\to T}u(x,t)=(T-t_0)^{-1}\lim_{\tau\to 1}g(x_0,0,\tau)=(T-t_0)^{-1}\hat g_{K_0}(1).\]
  From \eqref{eq:QZlarge}, we have
  \[\hat g_{K_0}(1)=\Wc(K_0)\sim \frac{1}{(3\mathbf{b})^{\frac 13}}K_0^{-\frac 13},\]
which yields $u^*(x_0)= \left (\frac{|\log(|X_0|)|}{9\mathbf{b}|X_0|}\right )^{1/3}$ and concludes the proof.
\end{proof}

\appendix

\section{The local Cauchy problem in $L^\infty_\beta(\Rb^3)$}\label{ap:localCauchy}
We prove the local well-posedness for
\[
u_t=\Delta u-\nabla\cdot(uv),\qquad
v=\nabla\Kc*u,\qquad
\Kc(x)=c_d|x|^{2-d},\quad d\geq3,
\]
in the weighted space
\[
L^\infty_\beta(\Rb^d)
=\big\{f:\|f\|_{L^\infty_\beta}
:=\operatorname*{ess\,sup}_{x\in\Rb^d}
\langle x\rangle^\beta|f(x)|<\infty\big\},\qquad \beta>1.
\]
\begin{theorem}\label{theo:Cauchy}
Let $d\geq3$, $\beta>1$, and $u_0\in L^\infty_\beta(\Rb^d)$.
There exists $T>0$, depending only on
$\|u_0\|_{L^\infty_\beta}$, and a unique
mild solution $u\in L^\infty((0,T);L^\infty_\beta(\Rb^d))$ satisfying
\begin{equation}\label{eq:local-mild-corrected}
u(t)=\Phi(t)*u_0-
\int_0^t\nabla\Phi(t-s)*(u(s)v(s))\,ds,
\qquad v(s)=\nabla\Kc*u(s),
\end{equation}
where $\Phi(x,t)=(4\pi t)^{-d/2}e^{-|x|^2/(4t)}$. Moreover, $u(t)\to u_0$ in
$L^p_{\mathrm{loc}}(\Rb^d)$ for every finite $p\geq1$ as $t\downarrow0$.
The solution extends uniquely to a maximal interval
$(0,T_{\max})$, and if $T_{\max}<\infty$, then
\[
\limsup_{t\uparrow T_{\max}}\|u(t)\|_{L^\infty_\beta}=+\infty.
\]
\end{theorem}
\medskip

\noindent We use the elementary Newtonian field estimate of
Lemma~\ref{lemm:01} below,
\begin{equation}\label{eq:local-field-bound}
\|\nabla\Kc*g\|_{L^\infty}
\leq C_{d,\beta}\|g\|_{L^\infty_\beta}, \quad \textup{for}\;\; \beta > 1.
\end{equation}
\begin{lemma}\label{lem:02}
Let $d\geq3$ and $\beta>1$. For $0<t\leq1$ and
$u,g\in L^\infty_\beta(\Rb^d)$, set $v=\nabla\Kc*g$.
Then
\begin{equation}\label{eq:local-bilinear}
\|\nabla\Phi(t)*(uv)\|_{L^\infty_\beta}
\leq C_{d,\beta}t^{-1/2}
\|u\|_{L^\infty_\beta}\|g\|_{L^\infty_\beta}.
\end{equation}
\end{lemma}
\begin{proof}
The elementary weight inequality
$\langle x\rangle^\beta\leq
C_\beta\langle x-y\rangle^\beta\langle y\rangle^\beta$
and \eqref{eq:local-field-bound} give
\begin{align*}
\langle x\rangle^\beta
|\nabla\Phi(t)*(uv)(x)|
&\leq C\|u\|_{L^\infty_\beta}
\|g\|_{L^\infty_\beta}
\int_{\Rb^d}|\nabla\Phi(z,t)|\langle z\rangle^\beta\,dz\\
&\leq C t^{-1/2}(1+t^{\beta/2})
\|u\|_{L^\infty_\beta}\|g\|_{L^\infty_\beta}.
\end{align*}
The last estimate follows from the Gaussian scaling
$z=\sqrt t\,w$. Since $t\leq1$, this proves the claim.
\end{proof}

\begin{proof}[Proof of Theorem~\ref{theo:Cauchy}]
Fix $0<T\leq1$ and consider the Banach space
$X_T=L^\infty((0,T);L^\infty_\beta(\Rb^d))$,
where functions are identified almost everywhere in time and space.
For $u\in X_T$ define
\[
\mathcal F[u](t)=\Phi(t)*u_0-
\int_0^t\nabla\Phi(t-s)*
\big(u(s)(\nabla\Kc*u(s))\big)\,ds.
\]
The same weight inequality and the Gaussian bound show that
\[
\sup_{0<t\leq1}\|\Phi(t)*u_0\|_{L^\infty_\beta}
\leq C_0\|u_0\|_{L^\infty_\beta}.
\]
By Lemma~\ref{lem:02}, for $u,w\in X_T$,
\begin{align*}
\|\mathcal F[u]\|_{X_T}
&\leq C_0\|u_0\|_{L^\infty_\beta}
+C_1\sqrt T\,\|u\|_{X_T}^2,\\
\|\mathcal F[u]-\mathcal F[w]\|_{X_T}
&\leq C_1\sqrt T
(\|u\|_{X_T}+\|w\|_{X_T})\|u-w\|_{X_T}.
\end{align*}
Choose $R=2C_0\|u_0\|_{L^\infty_\beta}$
(with the zero datum treated separately) and then $T>0$
such that $C_1\sqrt T R\leq1/4$.
The map $\mathcal F$ maps the closed ball of radius $R$
in $X_T$ into itself and is a strict contraction.
This yields a mild solution and uniqueness on the ball.
Uniqueness in the stated class follows by applying the
difference estimate on successive sufficiently short time
intervals, with the bounds of the two solutions fixed.

The nonlinear term in \eqref{eq:local-mild-corrected}
has $L^\infty_\beta$ norm at most $C\sqrt t\,\|u\|_{X_T}^2$.
On the other hand, the heat semigroup converges to the identity
in $L^p_{\mathrm{loc}}$ for every finite $p$ on bounded initial data.
Thus $u(t)\to u_0$ in $L^p_{\mathrm{loc}}$ as $t\downarrow0$.
For every $t_0>0$, the mild formula and standard heat-kernel
continuity also give continuity of $u$ in $L^\infty_\beta$
on compact subintervals of $(0,T)$.

Finally, restarting the same contraction argument at any
$t_0>0$ gives a lifespan bounded from below in terms of
$\|u(t_0)\|_{L^\infty_\beta}$, uniformly for bounded norms.
Therefore, if $T_{\max}<\infty$ and the weighted norm remains
bounded near $T_{\max}$, the solution extends beyond
$T_{\max}$, a contradiction.
\end{proof}

\section{Some elementary inequalities}
We provide some elementary estimates used in our analysis. 
\begin{lemma}\label{lemm:Linfbound_qint} For any $M > 0$, we have
\begin{equation}
    \sup_{|y| \geq M}|f(y)|^2 \lesssim \frac{1}{M}\sum_{k = 0}^2 \int_{|y| \geq M} |y|^{2k}|\nabla^k f(y)|^2 \frac{dy}{|y|^2}. 
\end{equation} 
\end{lemma}
\begin{proof} The proof uses the standard scaling argument and Sobolev inequality. For $R\geq M$, set $v(z)=f(Rz)$ on the fixed annulus
$1<|z|<2$. The Sobolev embedding $H^2\hookrightarrow L^\infty$
in dimension three gives
\[
\|f\|_{L^\infty(R<|y|<2R)}^2
\leq C\sum_{j=0}^2 R^{2j-3}
\int_{R<|y|<2R}|\nabla^j f(y)|^2\,dy.
\]
On this annulus $|y|\sim R$, the right-hand side is bounded by
\[
\frac{C}{R}\sum_{j=0}^2
\int_{R<|y|<2R}|y|^{2j}|\nabla^j f(y)|^2
\frac{dy}{|y|^2}.
\]
Taking the supremum over dyadic annuli $R=2^nM$, $n\geq0$,
and using $R\geq M$ proves the claim. \end{proof}

\begin{lemma}[Hardy-Littlewood-Sobolev inequality]  Let $p > 1$ and $\alpha = d\left(1 - \frac{1}{q} + \frac{1}{p} \right)$, we have 
\begin{equation}\label{iq:HS}
\left\|f \ast |x|^{-\alpha} \right\|_{L^q} \lesssim \|f\|_{L^p}.
\end{equation}
In particular, we have 
\begin{equation}
\| \nabla \mathcal K \ast u \|_{L^q} \lesssim \| u\|_{L^p}, \quad q = \frac{dp}{d + p} \in (1, d),
\end{equation}
and for $\beta > 1$, 
\begin{equation}
\| \mathcal K \ast u\|_{L^q} \leq C \|u\|_{L^\infty_\beta}, \quad q \in \left( \max \left\{1, \frac{d}{2 + \beta} \right\}, \frac{d}{2} \right). 
\end{equation}
\end{lemma}

\noindent We claim the following pointwise estimate of the Newtonian potential for $u \in L^\infty_\beta$.
\begin{lemma}\label{lemm:01}
Let $d\geq3$, $\beta>1$, and $f\in L^\infty_\beta(\Rb^d)$.
For every
$0<\sigma<\min\{\beta-1,d-1\}$,
\begin{equation}\label{est:pointwise_v}
|(\nabla\Kc*f)(x)|
\lesssim \|f\|_{L^\infty_\beta}
\langle x\rangle^{-\sigma}.
\end{equation}
In particular,
$\|\nabla\Kc*f\|_{L^\infty}\lesssim \|f\|_{L^\infty_\beta}$.
\end{lemma}
\begin{proof}
It is enough to bound
$I(x)=\int_{\Rb^d}|x-y|^{1-d}\langle y\rangle^{-\beta}\,dy$.
For $|x|\leq2$, the local singularity is integrable, and
the integral at infinity is finite because $\beta>1$.
For $r=|x|>2$, split the domain into
$|y|\leq r/2$, $r/2<|y|<2r$, and $|y|\geq2r$.
On the first region,
\[
I_1\leq Cr^{1-d}\int_{|y|\leq r/2}
\langle y\rangle^{-\beta}\,dy
\leq C\begin{cases}
r^{1-\beta},&\beta<d,\\
r^{1-d}\log(2+r),&\beta=d,\\
r^{1-d},&\beta>d.
\end{cases}
\]
On the middle region, $\langle y\rangle \sim r$ and
$\int_{|x-y|\leq3r}|x-y|^{1-d}\,dy\leq Cr$,
so $I_2\leq Cr^{1-\beta}$.
On the last region, $|x-y|\geq |y|/2$, we have
\[
I_3\leq C\int_{|y|\geq2r}|y|^{1-d-\beta}\,dy
\leq Cr^{1-\beta}.
\]
The conclusion follows by choosing $\sigma<d-1$.
\end{proof}

\section{Matlab symbolic computation} \label{ap:comNL}
\subsection{Nonlinear projection on the null modes}
\noindent The following MATLAB code implements the system satisfied by $(a_1, a_2, a_3)$ by projecting the nonlinear term onto the corresponding eigenmodes.

\lstset{language=Matlab,%
    breaklines=true,%
    morekeywords={matlab2tikz},
    keywordstyle=\color{blue},%
    morekeywords=[2]{1}, keywordstyle=[2]{\color{black}},
    identifierstyle=\color{black},%
    stringstyle=\color{mylilas},
    commentstyle=\color{mygreen},%
    showstringspaces=false,
    numbers=left,%
    numberstyle={\tiny \color{black}},
    numbersep=9pt, 
    emph=[1]{for,end,break},emphstyle=[1]\color{red}, 
}

\begin{lstlisting}
%% Compute the projection of -\nalba.(F\nabla\Phi_F) on H_{ijk}
clear all; clc;
syms X Y Z x;
syms a1 a2 a3 real;
N = 6;
H = sym ('H', [N+1 N+1 N+1]);
h = hermiteH([0:N], x/2); % define Hermite polinomials
% define H_{ijk}
for i = 1: N+1
 for j = 1: N+1
     for k = 1: N+1
        H(i,j,k) = subs(h(i),x,X)*subs(h(j),x,Y)*subs(h(k),x,Z);
     end 
 end
end

H6 = H(7,1,1) + H(1,7,1) + H(1,1,7);
H42 =  H(5,3,1)+H(5,1,3)+H(1,5,3)+H(3,5,1)+H(3,1,5)+H(1,3,5);
H222=  H(3,3,3);
H420 = H(5,3,1);
H600 = H(7,1,1);
% define F^2
F2 = a1^2*H222^2 + a2^2*H42^2 + a3^2*H6^2 + 2*a1*a2*H222*H42 ...
                             + 2*a1*a3*H222*H6 + 2*a2*a3*H42*H6; 
OmeX = exp(-X^2/4); % weight function in X
OmeY = exp(-Y^2/4); % weight function in Y
OmeZ = exp(-Z^2/4); % weight function in Z
% compute the norm Hijk
NormH222 = int(OmeZ*int(OmeY*int(H222^2 * OmeX, X,[-inf,inf]),...
                                  Y,[-inf, inf]), Z,[-inf, inf]);
NormH420 = int(OmeZ*int(OmeY*int(H420^2 * OmeX, X,[-inf,inf]),...
                                  Y,[-inf, inf]), Z,[-inf, inf]);
NormH600 = int(OmeZ*int(OmeY*int(H600^2 * OmeX, X,[-inf,inf]),...
                                  Y,[-inf, inf]), Z,[-inf, inf]);
% Define G_{ijk}(z) = z.\nabla H_ijk - |z|^2/2 H_ijk - 9 H_ijk
r2 = X^2 + Y^2 + Z^2;
G222 = (X * diff(H222,X) + Y*diff(H222,Y) + Z*diff(H222,Z)) ...
                                        - 1/2*r2*H222 - 9*H222;
G420 = (X * diff(H420,X) + Y*diff(H420,Y) + Z*diff(H420,Z)) ...
                                        - 1/2*r2*H420 - 9*H420;
G600 = (X * diff(H600,X) + Y*diff(H600,Y) + Z*diff(H600,Z)) ...
                                        - 1/2*r2*H600 - 9*H600;
% compute the projection of the nonlinear term on H_ijk
ProjNL_H222 = -1/18*int( OmeZ* int( OmeY* int(F2 * G222 * OmeX , X, [-inf,inf]), Y, [-inf, inf]), Z, [-inf, inf])/ NormH222;
ProjNL_H420 = -1/18*int( OmeZ* int( OmeY* int(F2 * G420 * OmeX , X, [-inf,inf]), Y, [-inf, inf]), Z, [-inf, inf])/ NormH420;
ProjNL_H600 = -1/18*int( OmeZ* int( OmeY* int(F2 * G600 * OmeX , X, [-inf,inf]), Y, [-inf, inf]), Z, [-inf, inf])/ NormH600;
% Output:
% ProjNL_H222 = 768*a1^2 + 7424*a1*a2 + 960*a3*a1 + 7680*a2^2;
% ProjNL_H420 = (800*a1^2)/9 + (4192*a1*a2)/9 + (160*a3*a1)/3 + 7424*a2^2 +13120*a3*a2;
% ProjNL_H600 = 768*a2^2 + 640*a2*a3 + (64*a1*a2)/9 + 30400*a3^2;
% Solving the system (a_1,a_2,a_3) ~ 1/s(a1,a2,a3)
eq1 = 768*a1^2 + 7424*a1*a2 + 960*a3*a1 + 7680*a2^2 + a1;
eq2 = (800*a1^2)/9 + (4192*a1*a2)/9 + (160*a3*a1)/3 + 7424*a2^2 + 13120*a3*a2 + a2;
eq3 = 768*a2^2 + 640*a2*a3 + (64*a1*a2)/9 + 30400*a3^2 + a3;
Sol = solve([eq1,eq2,eq3],[a1 a2 a3]);





 


\end{lstlisting}

\subsection{Matlab verification of the identity \eqref{id:H6P10onH6}.} \label{ap:projEonH6}
\noindent The following MATLAB code is to verify the algebraic cancellation \eqref{id:H6P10onH6}, which proves that the projection of $\hat E$ on $H_6$ is of order $s^{-3}$. 

\begin{lstlisting}
clear all; 
syms y1 y2 y3 s b Y Z x 'real';
assume(b, 'positive')
y = [y1, y2, y3]; % vector y
Y = y1^6 + y2^6 + y3^6; % define Y
al = 1/6;
h6 = hermiteH(6, x/2 *sqrt(2 *al));
H6 = subs(h6,x,y1) + subs(h6,x,y2) + subs(h6,x,y3); % define H6
Xi = -9*H6 + Y/3; % define Xi
G6 = 6*gradient(H6,y) - y'*H6 + 1/(3^3)*y'*Y ; % define G6 
ome = exp(-(y1^2 + y2^2 + y3^2)/12); % definition of the weight 
% Check the cancellation of the projection of E on H6 using P10
P1 = 100*Y/9*(y1^4+y2^4+y3^4) + 40/3*(y1^(10)+y2^(10)+y3^10);
P2 = 6*Y*(H6 - Y/27) + 1/3*Y*y*gradient(H6 - Y/27,y);
P3 = -1/3*gradient(Y,y)'*G6 + divergence(Xi*G6,y);
H6P10 = -9*H6 + b*(P1 + P2 + P3);% define -9H_6 + b P10
% compute the projection of -9H_6 + b P_10 on H6
ProjH6P10onH6 = int(int(int(H6P10 * H6 * ome, y1, [-inf, inf]), y2, [-inf, inf]), y3, [-inf, inf])
% Output: 14929920 \sqrt{12} \pi^{3/2}(273600 b - 1)
\end{lstlisting}

\subsection{Matlab verification of the identities \eqref{id:ProjSnonH6} and \eqref{id:ProjSnonH42H222}} \label{ap:projSonHijk}
\noindent The following MATLAB code is to compute the projection of $S_\natural$ on $H_6, H_{42}, H_{222}$, yielding the identities \eqref{id:ProjSnonH6} and \eqref{id:ProjSnonH42H222}. 

\begin{lstlisting}
clear all; 
syms y1 y2 y3 x q6 q42 q222 'real';
y = [y1, y2, y3]; % vector y
al = 1/6;
N = 11;
H = sym ('H', [N+1 N+1 N+1]);
h = hermiteH(0:N, x/2*sqrt(2 *al)); % define Hermite polinomials
% define H_{ijk}
for i = 1: N+1
 for j = 1: N+1
     for k = 1: N+1
        H(i,j,k) = subs(h(i),x,y1)*subs(h(j),x,y2)*subs(h(k),x,y3);
     end 
 end
end
% define H6, H42, H222
H6 = H(7,1,1) + H(1,7,1) + H(1,1,7);
H42 =  H(5,3,1)+H(5,1,3)+H(1,5,3)+H(3,5,1)+H(3,1,5)+H(1,3,5);
H222 =  H(3,3,3);
% define the weighted functions
ome1 = exp(-y1^2/12);
ome2 = exp(-y2^2/12);
ome3 = exp(-y3^2/12);
% compute the norms of H6, H42, H222
NormH222 = int(ome3*int(ome2*int(H222 * H222 * ome1, y1, [-inf, inf]), y2, [-inf, inf]), y3, [-inf, inf])
NormH42 = int(ome3*int(ome2*int(H42 * H42 * ome1, y1, [-inf, inf]), y2, [-inf, inf]), y3, [-inf, inf])
NormH6 =int(ome3*int(ome2*int(H6 * H6 * ome1, y1, [-inf, inf]), y2, [-inf, inf]), y3, [-inf, inf])
% Define Sijk for i+j+k = 6
S6 =  2/al*gradient(H6,y)'*gradient(H6,y) -y*gradient(H6*H6,y)-18*H6*H6; 
S42 = 2/al*gradient(H6,y)'*gradient(H42,y) -y*gradient(H6*H42,y) - 18* H6 * H42;
S222 = 2/al*gradient(H6,y)'*gradient(H222,y) -y*gradient(H6*H222,y)- 18* H6 * H222;
Sijk6 = q6*S6 + q42*S42 + q222*S222;
% Projection of S on H6, ouput = - 547200*q6 - 5760*(q42 +q222)
ProjSonH6 = (1/NormH6)*int(ome3*int( ome2* int(Sijk6 * H6 * ome1, y1, [-inf, inf]), y2, [-inf, inf]), y3, [-inf, inf])
% Projection of S on H42, output = -118080(q42 + q222)
ProjSonH42 = (1/NormH42)*int(ome3*int( ome2* int(Sijk6 * H42 * ome1, y1, [-inf, inf]), y2, [-inf, inf]), y3, [-inf, inf])
% Projection of S on H222, output = 0
ProjSonH222 = (1/NormH222)*int(ome3*int( ome2* int(Sijk6 * H222 * ome1, y1, [-inf, inf]), y2, [-inf, inf]), y3, [-inf, inf])
\end{lstlisting}

\def\cprime{$'$}


\end{document}